\documentclass[11pt,reqno]{amsart}
\usepackage{amsmath,amssymb,mathtools,booktabs,array,placeins}
\usepackage[margin=1.045in]{geometry}
\usepackage[hidelinks]{hyperref}
\newcommand{\pubauthors}{%
  \author{Mariia Matveeva}%
  \author{Alexei Miasnikov}%
}
\newtheorem{theorem}{Theorem}[section]
\newtheorem{proposition}[theorem]{Proposition}
\newtheorem{lemma}[theorem]{Lemma}
\newtheorem{corollary}[theorem]{Corollary}
\newtheorem*{theoremA}{Theorem A}
\newtheorem*{theoremB}{Theorem B}
\newtheorem*{theoremC}{Theorem C}
\theoremstyle{definition}
\newtheorem{definition}[theorem]{Definition}

\newcommand{\can}{\operatorname{can}}
\newcommand{\Can}{\mathrm{Can}}
\newcommand{\Rel}{\mathrm{Rel}}
\newcommand{\Cycl}{\mathrm{Cycl}}
\newcommand{\SCan}{\mathrm{SCan}}
\newcommand{\st}{\operatorname{st}}
\newcommand{\en}{\operatorname{end}}
\newcommand{\nc}[1]{\langle\!\langle #1\rangle\!\rangle}
\newcommand{\idea}{\noindent\emph{Idea of the proof.}\ }
\newcommand{\new}{\textup{(new)}}
\newcommand{\old}{\textup{(A)}}
\newcommand{\pos}[1]{(#1)_+}
\newcommand{\D}{\mathcal D}
\newcommand{\Fam}{\mathcal F}
\newcommand{\Zed}{\mathcal P}
\newcommand{\dd}{d_{\mathrm{ev}}}
\newcommand{\capC}{\lambda_C}
\begin{document}
\title[Free Burnside groups of odd exponent IV: an outline]{The free Burnside groups of odd exponent~IV.\\ Exponents at least 333: an outline of the proof}
\pubauthors
\date{}
\begin{abstract}
We outline a proof that the free Burnside group $B(m,n)$ is infinite for $m\ge2$ and every odd $n\ge333$. We keep the nesting constant ten in the construction of canonical forms. In comparing two periodic translates we charge only those ends at which the choices of the neighbours differ or the junctions cease to correspond. This permits a lower threshold in the decision process. A second saving comes from measuring both losses on a single periodic word, keeping the residue of its length modulo the period.
\end{abstract}
\maketitle

\section{Introduction}\label{sec:intro}

\subsection{The theorem}
Let $F$ be the free group on $x_1,\ldots,x_m$. Put
\[
 B(m,n)=F/\nc{w^n:w\in F}.
\]
\begin{theorem}\label{thm:main}
If $m\ge2$ and $n\ge333$ is odd, then $B(m,n)$ is infinite.
\end{theorem}

\subsection{The series}
Paper~III proves the theorem for odd $n\ge377$ \cite[Theorem~1.1]{III}.
Its outline \cite[\S\S1--3]{IIIout} describes the rank induction and the two estimates on a tenth power in the middle of a product. For earlier results see \cite[\S1]{IIIout}. We treat the remaining cases $333\le n\le375$ in this outline of Paper~IV. The full argument is given in Paper~IV \cite{IV}, Theorem~{1.1}, Section~{2.1} and Lemma~{20.1}.
We use the construction of Atkarskaya, Rips and Tent (ART) \cite{ART}. The mark \old{} indicates a recalled statement or definition, with the constants of Table~\ref{tab:const} where applicable. The mark \new{} indicates a change of statement or argument.

\subsection{What changes below 377}
In Paper~III a neighbour affects fewer than $\varepsilon=2\tau+1$ periods, and the two thresholds are $n-(11\tau+5)$ and $n/2+5\tau+2$. Requiring their difference to be at least $\varepsilon$ gives $n\ge36\tau+16$, hence the odd floor $36\tau+17=377$. We retain $\tau=10$. Write $U$ for the threshold read first and $L$ for the other threshold. The first neighbour of a site always reads $U$. This observation allows us to bound the output independently of $L$.

To lower $L$ we compare the two ends of a repeated word separately. A matched end at which the neighbouring states agree costs nothing. Even when both states can change, one often needs only equality of the two labels. We may then assume that the labels differ when comparing states.

The upper limit on $U$ comes from a different comparison. An occurrence which becomes short after turns of its neighbours must be harmless in every choice of their states. At an integral threshold its loss can be counted to within a letter. With the cutoff $53$ the resulting bound and the corresponding estimate at the far end of an operand meet at $U=219$. We obtain the floor $32\tau+13=333$. We use the ordinary source bound and the one-pair estimate with the constants of Table~\ref{tab:const}.

\subsection{The three assertions}
Throughout the rank step, $n$ is odd and $333\le n\le375$. The step assumes the induction hypotheses through rank $r-1$, $r\ge2$. We state the assertions in the notation of Sections~\ref{sec:art} and~\ref{sec:red}. Their counterparts are \cite[Lemma~20.11, Theorem~7.9 and Proposition~19.12]{III}.
\begin{theoremA}[Splicing \new]
Let $r\ge2$, let $V$ be primitive and cyclically reduced with $V^n\notin\Rel_1\cup\dots\cup\Rel_r$. If $L_1V^{10}R_1$ and $L_2V^{10}R_2$ are in $\Can_r$, then $L_1V^NR_2\in\Can_r$ for every $N\ge10$.
\end{theoremA}
\begin{theoremB}[Periodic shifts \new]
Let $C=\can_r(Z)$ be the result for product data or prefix data, and let $V^{10}$ be a window in the middle of $C$ with $V\in\Cycl_{r-1}$ primitive, $V^n\notin\bigcup_{i=1}^r\Rel_i$, and $V$ admitting a marked cyclic shift. Then no long occurrence of $C$ is properly contained in the window. In particular, if a word $u$ occurs as a long occurrence of $C$ at the positions $p'+j|V|$, $0\le j<M$, all properly contained in the window, then $M\le7$.
\end{theoremB}
\begin{theoremC}[Windows without a properly contained long occurrence \new]
In the setting of Theorem~B, let $V_0=wG$, $w=a^ma_0$, be a marked cyclic shift of $V$, and suppose that $m\ge11$ or that $V$ is cyclically $11$-free of rank $r$. Then some long occurrence of $C$ is properly contained in the window.
\end{theoremC}

Theorems B and C exclude the same marked window. They yield the product and prefix triangles at rank $r$. In their proofs we splice only at rank $r-1$. Theorem~A gives splicing at rank $r$ for the next step. A separate argument on powers of a conjugate permits passage to the limit.

\section{The construction of ART}\label{sec:art}
\subsection{Words and ranks \old}
We recall the conventions of \cite[\S2.1]{III}.
Letters are the generators $x_i$ and their inverses. Words are reduced unless said otherwise, $|w|$ is the length of $w$, and $AB$ denotes a product without cancellation, $A\cdot B$ a product in which cancellation may occur. A primitive word is nonempty, reduced and not a proper power. Positions start at zero and intervals of positions are half open.
A word $w$ cyclically contains $A$ if $A$ is a subword of a cyclic shift of $w$.
For $j\ge0$ we write $G_j=F/\nc{\Rel_0,\dots,\Rel_j}$ and $A\equiv B$ for equality in $G_j$, the rank being named.
$\Can_{-1}$ is the set of all words, $\Can_0$ the set of reduced words, $\can_0$ is free reduction and $\Rel_0=\{1\}$.
A word $A$ is in $\Cycl_0$ if it is cyclically reduced, and in $\Cycl_j$, $j\ge1$, if it is cyclically reduced, $A^\tau$ is a subword of a word of $\Can_j$, and $A=A_1^K$ for an integer $K\ge1$ and a primitive word $A_1$ with $A_1^n\notin\Rel_0\cup\dots\cup\Rel_j$ (ART, Definition~4.2).
In the notation of ART, Section~4.3, we have
$\Rel_1=\{x^n: x\text{ a letter}\}$,
$\Rel_2$ is the set of $x^n\in\Cycl_1$ with $x$ primitive, $|x|>1$, such that $x$ cyclically contains no $a^\tau$ with $a\ne1$ cyclically reduced,
and for $r\ge3$, $\Rel_r$ is the set of $x^n\in\Cycl_{r-1}$ with $x$ primitive such that, whenever $x$ cyclically contains $a^\tau$ with $a\in\Cycl_0$ primitive, $a^n\in\Rel_1\cup\dots\cup\Rel_{r-1}$.

A \emph{root of rank $r$} is a primitive word $a$ with $a^n\in\Rel_r$.
A fractional power of rank $r$ is a subword $u$ of $a^k$ for a root $a$ of rank $r$ and an integer $k\ge1$. The opposite orientation uses the inverse root. The measure on the specified root is $\Lambda_a(u)=|u|/|a|$, denoted by $\Lambda_r(u)$ when independent of the reading (the oriented convention for ART, Definition~3.1).
A \emph{maximal occurrence of rank $r$} is an occurrence of a fractional power of rank $r$ which has no proper prolongation (ART, Definition~4.14, Remark~4.17). Maximality refers to all roots of rank $r$.
A \emph{long occurrence} in a word of $\Can_{r-1}$ is a maximal occurrence of rank $r$ of measure at least $\theta$, where $\theta=53$.
For $\kappa\ge0$, a word is $\kappa$-bounded of rank $r$ if every fractional power on every rank-$r$ root has measure at most $\kappa$. The $\kappa$-bounded words in $\Can_{r-1}$ form $\SCan_{\kappa,r}$. This extends ART, Definition~4.63, which assumes $\kappa\ge n/2$, to all readings for $\kappa\ge0$. For $\kappa\ge\tau+1$ it suffices to test maximal occurrences, by \cite[Lemma~3.1(a)]{III}.
A word is $\alpha$-free modulo rank $j$ if it contains no $a^\alpha$ with $a$ primitive and $a^n\notin\Rel_1\cup\dots\cup\Rel_j$, and $\alpha$-free of rank $j$ if it contains no $a^\alpha$ with $a^n\in\Rel_j$ (ART, Definition~3.6).
A canonical triangle of rank $j$ is a triple $(D_1,D_2,D_3)$ of words that are $\tau$-free modulo rank $j$ with $D_1\cdot D_2\equiv D_3$ in $G_j$.
We use the triangle convention of Paper~III. In particular a side at rank $r-1$ contains fewer than ten periods of any rank-$r$ root.

\subsection{The induction hypotheses}\label{sec:ih}
At stage $r\ge1$ the data of the ranks $0,\dots,r-1$ are given and satisfy, for $i=0,\dots,r-1$, the following statements (ART, Section~3). We use ART's IH~1--9 and IH~11--13, making the distinct-root convention explicit in the equal-rank clause of IH~5. IH~10 is changed in its compatibility clause as specified below.
\begin{description}
\item[IH 1] $\can_i$ is uniquely defined on $\Can_{i-1}$, and $\Can_i=\{\can_i(w): w\in\Can_{i-1}\}$.
\item[IH 2] $\Can_i\subseteq\Can_{i-1}$.
\item[IH 3] $\Rel_0,\dots,\Rel_{r-1}$ are closed under cyclic shifts and inverses and pairwise disjoint, $\Rel_0=\{1\}$, and every element of $\Rel_i$, $i\ge1$, is the $n$-th power of a primitive word.
\item[IH 4] For $i\ge1$, if $A\in\Can_{i-1}$ contains no fractional power of rank $i$ of $\Lambda_i$-measure $>\frac n2-5\tau-2$ $(=\frac n2-52)$, then $A\in\Can_i$.
\item[IH 5] Let $x^n\in\Rel_j$, $y^n\in\Rel_{j'}$, $1\le j\le j'\le r-1$, with a common prefix $c$. If $j<j'$, then $|c|<2|y|$. If $j=j'$, $x\ne y$ and $|x|\le|y|$, then $|c|<\min\{(\tau+1)|x|,2|y|\}$.
\item[IH 6] If $A\in\Can_i$, then $\can_i(A)=A$.
\item[IH 7] $\can_i(A^{-1})=\can_i(A)^{-1}$.
\item[IH 8] $A\equiv B$ in $G_i$ if and only if $\can_i(A)=\can_i(B)$.
\item[IH 9] No nonempty subword of a word of $\Can_i$ is trivial in $G_i$.
\item[IH 10] For $A,B\in\Can_i$ there is a canonical triangle $(D_1,D_2,D_3)$ of rank $i$ with $A=A'D_1X$, $B=X^{-1}D_2B'$, where $X\cdot X^{-1}$ is the maximal cancellation in $A\cdot B$, and $\can_i(A\cdot B)=A'D_3B'$. If $i\ge1$ and $(D_1^{(i-1)},D_2^{(i-1)},D_3^{(i-1)})$, with $A=A''D_1^{(i-1)}X$, $B=X^{-1}D_2^{(i-1)}B''$ and $\can_{i-1}(A\cdot B)=A''D_3^{(i-1)}B''$, is the chosen canonical triangle of rank $i-1$ of $(A,B)$, then $A'$ is a prefix of $A''$, $B'$ is a suffix of $B''$, and $D_1=D_1^{(i-1)}$, $D_2=D_2^{(i-1)}$ imply $D_3=D_3^{(i-1)}$.
\item[IH 11] If $L_1A^\tau R_1,L_2A^\tau R_2\in\Can_i$, where $A$ is primitive and cyclically reduced and $A^n\notin\Rel_0\cup\dots\cup\Rel_i$, then $L_1A^NR_2\in\Can_i$ for every $N\ge\tau$.
\item[IH 12] If $A_1$ is a prefix of a word of $\Can_i$, there is a canonical triangle $(D_1,1,D_3)$ of rank $i$ with $A_1=A_1'D_1$ and $\can_i(A_1)=A_1'D_3$.
\item[IH 13] If $A^n\not\equiv1$ in $G_i$, there are natural numbers $K,M_0$ and words $W,Z,\widetilde A$, with $\widetilde A$ conjugate to $A$ in $G_i$, such that $\can_i(A^M)=W\widetilde A^{M-K}Z$ for all $M\ge M_0$.
\end{description}
For $i=0$ these are ART, Proposition~4.1, with the trivial triangles.
\begin{definition}[Chosen canonical triangles \old]\label{def:chosen}
For each rank $i$ and each pair $A,B\in\Can_i$ one canonical triangle as in IH~10 is fixed, and for each prefix as in IH~12 one triangle $(D_1,1,D_3)$. These are the \emph{chosen canonical triangles} of rank $i$.
The choice is \emph{compatible with inversion}. If $(D_1,D_2,D_3)$ is chosen for $A\cdot B$, then $(D_2^{-1},D_1^{-1},D_3^{-1})$ is chosen for $B^{-1}\cdot A^{-1}$.
\end{definition}
For $B=A^{-1}$ take the trivial triangle. Otherwise choose once for each pair interchanged by inversion. The decisions commute with inversion as in \cite[Lemma~4.23]{III}.
At rank one, $\Can_1$ is the set of reduced words in which every maximal power $x^k$ of a letter (a syllable) has $|k|\le\frac{n-1}2$.
The three sides of every chosen canonical triangle of rank one are powers of one letter, and $D_1,D_2$ are $(\tau-1)$-free modulo rank one.
The initial verification uses syllable reduction as in \cite[\S20]{III}.

\subsection{Turns}
Let $u=a^ka_1$ be a maximal occurrence of rank $r$ in $A=LuR\in\Can_{r-1}$, where $a=a_1a_2$, $a^n\in\Rel_r$ and $|u|\ge\tau|a|$.
The complement is $v=a^{-n}\cdot u$. In the low case $ut=a^n$ as words and $v=t^{-1}$. In the high case $u=a^nv$ as words. The \emph{turn} replaces $u$ by $v$ and computes $\can_{r-1}(L\cdot v\cdot R)$ (ART, Definition~4.21).
ART, Lemma~4.25, distinguishes Types~1--4. The turn is of Type~1 if $k\ge n+\tau$, and of Type~2, $\can_{r-1}(LvR)=L'D_3v'E_3R'$ with canonical triangles $(D_1,D_2,D_3)$, $(E_1,E_2,E_3)$ of rank $r-1$ and the remainder $v'$ of $v$, if $\tau\le\Lambda_a(u)\le n-2\tau$.
In Type~1 the output is $LvR$ literally. In Type~3 it is $L'D_3'E_3\widetilde R$, where $D_3'$ is a nonempty prefix of an old side, and in Type~4 it is $L'E_3\widetilde R$. In the latter two cases $\widetilde R$ may retain a terminal part of the original periodic occurrence before its right context. In Type~2, prolong $v'$ maximally in the output along the phased $a^{-1}$-line of its complement to obtain $\widehat v$ (ART, Remark~4.34 and Lemma~4.35). The occurrence corresponding to an occurrence $g$ after a turn is the one of ART, Convention~4.39.
Two adjacent long occurrences are essentially non-isolated if turning one can change the side of the other for some choices of sides. In a product run the seam occurrence at a given threshold is the unique maximal occurrence strictly exceeding it. The run specifies the flanks and their bounds. We use the chosen triangles in all turns.

\section{The parameters and the route through the exponents}\label{sec:route}
Write $H=n/2$, $h=(n-1)/2$. Depth $d$ means the bound $n-d$ on the measure. In particular $\kappa_0^B=n-d_B$ and $\kappa_0^C=n-d_C$ are the ordinary bounds for the words to which the two window arguments apply. The construction uses
\[
 \lambda=H+31,\quad \kappa=\lambda+10,\quad K=\kappa+21,\quad
 \vartheta_1=K+21,\quad p_e=\vartheta_0=K+31 .
\]
We use $\capC$ (denoted by $c$ in Paper~IV) for an upper endpoint for \emph{outputs}. Every rank-$r$ output reading lies strictly below it, including when $\capC=h+31$. We subtract the endpoint itself in computing the available difference $D=\kappa_0-\capC$. Letters used locally for words, roots and positions are independent of the parameters in the table.

\begin{table}[ht]
\centering\small
\caption{Constants for odd $n$ below $377$.}\label{tab:const}
\begin{tabular}{@{}lccc@{}}
\toprule
$n$ & $337$--$375$ & $335$ & $333$\\
\midrule
$\tau,\varepsilon$ & $10,21$ & $10,21$ & $10,21$\\
$\theta$ & $53$ & $53$ & $53$\\
$U$ & $n-115$ & $220$ & $219$\\
$L$ & $n-136.5$ & $198.5$ & $197.5$\\
$U-L$ & $21.5$ & $21.5$ & $21.5$\\
$\capC$ & $H+31$ & $198$ & $197$\\
$d_B,d_C$ & $116,115$ & $115,115$ & $115,115$\\
$D^B,D^C$ & $H-147,H-146$ & $22,22$ & $21,21$\\
\midrule
family depth $w=\theta+21$ & $74$ & $74$ & $74$\\
ordinary source $\mu_0$ & $n-83$ & $252$ & $250$\\
comparison subdomain $n-w-11$ & $n-85$ & $250$ & $248$\\
evaluation depth $\dd=\theta+42$ & $95$ & $95$ & $95$\\
power bound $t=n-\dd-10$ & $n-105$ & $230$ & $228$\\
\bottomrule
\end{tabular}
\end{table}

\subsection{The two windows for the thresholds \new}
Set $\lambda_1=U$, $\lambda_2=L$. We give sufficient conditions for our choices. For $335\le n\le375$ take
\[
 U=n-115,\qquad (n+62)/2\le L\le U-21.5.
\]
The width is $H-167.5$, zero at $335$. At $333$ take $U=n-114$ and the same inequalities, giving $197.5\le L\le197.5$. The first-entry and tie tests use the same inequality $n+2\tau+4\varepsilon\le2U$. At $335,333$ it reads respectively $439\le440$, $437\le438$.

\subsection{Which estimates change}
For $335\le n\le375$ we take $(U,L)=(n-115,n-136.5)$, and $(219,197.5)$ at $333$. The table lists the estimates that depend on the exponent, with the exponents at which each is needed. The three-source estimate with threshold $\capC+11$ and the overlap bound for unequal periods are used at every exponent.
\begin{center}\small
\begin{tabular}{@{}l>{\raggedright\arraybackslash}p{.56\linewidth}@{}}
\toprule
$n$ & Estimate used\\
\midrule
$375$ (B); $373,375$ (C) & first bounded seam word ($2d+142\le n$)\\
$333$--$373$ (B); $333$--$371$ (C) & one extra turn of a covering seam occurrence\\
$333$--$355$ (B) & partial crossing: one or two extra turns, two fractions of distinct lengths, not ordered\\
$333$--$353$ (C) & partial crossing: last run word, bound $\capC+31$\\
$333$--$345$ & one-sided decision and energy decrease\\
$345$ & strict joint bound $H+57<U$\\
$333$--$343$ & joint estimate for an operand and its turn\\
$333$--$341$ & full splice at both ends of the far neighbour\\
$333,335$ & integral loss and common depth $115$\\
$333$ & integer upper threshold and direct visibility\\
\bottomrule
\end{tabular}
\end{center} For the parameters see Paper~IV, Section~{2.2} and Table~{1}.

\section{Turns of a family and integral loss}\label{sec:family}
Write $\Fam$ for the words of $\Can_{r-1}$ in which all long occurrences have measure at most $n-w$. A family $F$ is a subset of the long occurrences of $A\in\Fam$, in their order in $A$. Two members are adjacent if no member intervenes. Write $A_\gamma$ for the word after turning the members of $\gamma\subseteq F$, and $s_\gamma(g)=g^\gamma$ for the occurrence corresponding to $g$. When the centre turns, use the prolongation of the complementary remainder. Otherwise follow the retained part. We first justify this convention. Choose a base occurrence of length at least $\theta b$ for each label, and keep the actual overlap at each cut. If one neighbouring bit changes without changing the length, the reading at the protected block is unchanged.

\begin{lemma}[Overlap and one turn \old]\label{lem:overlap}
Distinct maximal occurrences with root lengths $b,c$ overlap in fewer than $11\min(b,c)$ letters, in fewer than $b$ for $b=c$, and in fewer than $b/2$ for inverse cyclic shifts. For $b\ne c$ the overlap is also $<b+c-\gcd(b,c)$. In a Type~2 turn of measure $q$ with $11\le q<n-31$, the remainder has more than $n-q-20$ periods. Its prolongation has fewer than $n-q+20$ periods and turning it recovers the word.
\end{lemma}
As for \cite[Lemmas~3.1 and~3.2]{III}, with the constants of Table~\ref{tab:const}. In the unequal case an overlap of length $b+c-\gcd(b,c)$ has period $\gcd(b,c)$ by \cite{FW}. The longer primitive root would be a proper power. In particular a neighbour of period $c$ can change an end of period $b$ by less than
\[
 10b+\min\{11\min(b,c),b+c\}
\]
letters, counting the overlap and the triangle side.

\begin{lemma}[C, the two overlaps \new]\label{lem:core}
Let $g$ be maximal of period $b$, $|g|=qb+\rho$, $0\le\rho<b$. Let $o_L,o_R$ be the overlaps with distinct maximal occurrences at its two ends, zero at a missing end. Then
\[
 o_L+o_R\le21b+\rho-1.
\]
\end{lemma}
\idea If one overlap is at most $10b$, use the strict $11b$ bound at the other. Otherwise put $o_L=10b+x$, $o_R=10b+y$. Each neighbouring period is less than $10b$, since a period of length at least $10b$ would cyclically contain a tenth power of the current rank. Write the periods as $10b-u,10b-v$. The unequal-period estimate gives $0<u,v<b$, $x+u<b$, $y+v<b$. On the two-sided $b$-periodic extension of $g$ the intervals
\[
 [-u,x+u),\qquad [b+\rho-y-v,b+\rho+v)
\]
have periods $u,v$ respectively. Indeed sliding by the neighbouring period is sliding by $-u$ or $-v$ modulo $b$. If $x+y\ge b+\rho-\gcd(u,v)$, the common interval has length at least $u+v-\gcd(u,v)$. Its gcd period extends across both intervals since it contains a full period of each. Their union has length at least $b+\gcd(u,v)$, contradicting primitivity by a second application of \cite{FW}. This argument takes place in the original word.

\subsection{The central part of a kept occurrence}
Throughout the construction the central part of a kept occurrence is
\[
 \Zed(g)=[o_L+10b,\,|g|-o_R-10b)
\]
in coordinates starting at $g$, using the nearest long neighbours. For a subfamily one may retain these same allowances. The interval contains at least $12b+1$ letters by Lemma~\ref{lem:core}.

\begin{proposition}[$K_{\theta}$ \new]\label{prop:ktheta}
Let $A\in\Fam$ and $\gamma\subseteq F$.
\begin{enumerate}
\item The turns in $\gamma$ may be performed in any order. The next member has measure $>11$ and $<n-31$. The word $A_\gamma$ and the distinct ordered maximal occurrences $g^\gamma$ are independent of the order. Turning $g^\gamma$ for $g\in\gamma$ gives $A_{\gamma\setminus\{g\}}$.
\item For each choice at $g$ a fixed block of eleven periods identifies its image. For the kept choice use the middle eleven periods of $\Zed(g)$ rounded to letters, pairing inverse placements. For the turned choice use the middle eleven periods in the line coordinates $[|g|-nb,0)$ of the original complement. In the kept case put
\[
 p_L=\st(g)+21b,\qquad p_R=\en(g)-21b .
\]
The marks $[p_L,p_L+10b)$ and $[p_R-10b,p_R)$ survive. The left end measured from $p_L$ depends only on the choices at $g$ and its left neighbour, and the right end measured from $p_R$ only on those at $g$ and its right neighbour. For the turned choice measure from the complement block.
\item Toggling a neighbour changes only the facing end. Both the loss and the gain are $<21b$, or $<11b$ for equal root lengths. On adding the neighbour to $\gamma$ the signed change in periods lies in $(-11,10.5)$ for roots that are cyclic shifts of one another before the turn, and in $(-10.5,11)$ for inverse shifts.
\end{enumerate}
\end{proposition}
\idea One face can lose at most $o_i+10b-1\le21b-2$ letters. Together the two cuts leave at least $12b+3$ original letters by Lemma~\ref{lem:core}. This gives the retained part needed in the one-turn argument of \cite[Lemma~3.3]{III}. Each end of the complement block has allowance $31b$, against a face change and a triangle trim totalling at most $31b-2$. The facing turn may precede or follow the central turn. For inverse shifts the overlap is $<b/2$, giving the indicated one-sided improvements.

Insert the rotated inverse relator at a fixed cut of each selected $\Zed(g)$. In prefix coordinates $P_g(t)$ on the periodic line, the shift $t\mapsto t-nb$ multiplies on the left by $P_g(-nb)P_g(0)^{-1}$. Earlier multipliers enter in their original order, also in backward coordinates on a turned member. All orders give the same terminal vertex in $G_{r-1}$ and the same vertices of the protected blocks. IH~8 fixes the word and IH~9 locates the blocks. Turn a selected member last to obtain the reverse assertion. For $\theta=53$ use \cite[Lemma~3.3]{III} with $53-42=11$ and $74-42=32$.

\begin{corollary}[Repeated junctions \new]\label{cor:marks}
In a family as above suppose the data from a position $e\le\en(g^-)-32p$ to $\en(g)$, including the phased lines, the end of the left neighbour $g^-$ of period $p$ and the start of $g$, are translates of the corresponding data for another adjacent pair. Then the left-end functions of the two second members coincide in the coordinates of Proposition~\ref{prop:ktheta}. The reflected assertion holds at a right junction.
\end{corollary}
\idea Use the comparison between two tenth powers in \cite[Lemma~3.5(a)--(c)]{III}. With $s=\en(g^-)$ the first kept block lies at $[s-32p,s-21p)$, and the second mark starts at $p_L(g)$ in the phase of $\st(g)$ modulo $b$. Use the original complement coordinates also for the second mark if it turns. The interval determining the carrier can depend on the remote overlap. The marks used in comparing the two ends are determined by the translated data alone.

Thus the sides obey the four assertions of \cite[Lemma~4.13]{III}. The two face functions add, a single toggle preserving length preserves the word, and the sum in periods of the readings of opposite central choices with the same neighbours lies strictly between $n-20$ and $n+20$. The reserve for identifying a side after the cuts is at least $11b+4$ in the limiting complement count. We use these intervals also in following a whole sequence of turns, locating the visible part at a cut, comparing the decisions at a fixed word, and finding the output ceiling. The details of the marked comparisons are in Paper~IV, Lemmas~{3.3}, {3.4}, {3.5} and~{3.8}.

\begin{lemma}[$I_2$, integral loss \new]\label{lem:i2}
For $A\in\Fam$, let $\gamma,\delta$ agree at $g$, whose root length is $b$. If $|s_\gamma(g)|=qb+\rho$, $0\le\rho<b$, then
\[
 |s_\gamma(g)|-|s_\delta(g)|\le D_I b+\rho-1,\qquad D_I=4\tau+1=41.
\]
In particular, for each integer $k\ge0$,
\[
 |s_\gamma(g)|\ge(k+41)b\quad\Longrightarrow\quad |s_\delta(g)|>kb .
\]
\end{lemma}
\idea Measure both face changes on the \emph{same} occurrence in $A_\gamma$. The end functions allow the two toggles to be taken separately from that word. For an addition charge the overlap and facing input side. For a removal perform the original addition last in forming $A_\gamma$. What it gained is bounded by the overlap with the placed inverse and the facing output side there, even if the inverse is very long. Both overlapping neighbours are thus read in $A_\gamma$, even for opposite directions of change. Each charge is at most an overlap plus $10b-1$ letters of a triangle side. Apply Lemma~\ref{lem:core} there and discard gains. With one neighbour the bound $<21b$ suffices. The consequence depends on integrality of $k$. At $L$ we use the separate face bounds.

\section{The decision and the canonical map}\label{sec:decision}
\subsection{Certification sequences and the decision process}\label{sec:cert}
For $j\ge0$ let $t(j)$ be the number of digits $1$ in the binary expansion of $j$, and put $m(j)=2$ if $t(j+2)$ is odd and $m(j)=1$ otherwise.
By \cite[Lemma~6.2]{III} we have $(m(0),\dots,m(9))=(2,1,2,1,1,2,2,1,1,2)$. The word $m$ is overlap-free, hence it contains no subword $BBb$ with $b$ a nonempty prefix of $B$, and in particular no three consecutive equal values. This is the property ART require of $m$ (ART, Section~5.3).
In particular $m(1)=1$. Since $t(2j+1)=t(2j)+1$, the shift by two gives $m(2j)\ne m(2j+1)$. Thus adjacent equal labels start only at odd indices.
Let $A\in\Fam$.
Let $(u_0,\dots,u_t)$, $t\ge1$, be consecutive long occurrences of $A$ with complements $v_i$.
Use the same cutoff $\theta$ for members and for the terminal test. The list certifies to the right of $u_0$ when the following conditions of ART, Definition~5.3, hold.
(1) $u_1$ is essentially non-isolated from $u_0$.
(2) there is a choice $f_i\in\{u_i,v_i\}$ such that in the witness $W=L'\ulcorner f_0\dots f_t\urcorner R'$ the occurrences corresponding to $f_i$ have $\Lambda_r(f_i)\le\lambda_{m(i)}$, $1\le i\le t$.
(3) turning $f_0$ in $W$ does not decrease the measure of the occurrence corresponding to $f_1$, and $f_0=u_0$ in case of equality.
(4) for $2\le i\le t$, turning $f_i$ in $W$ makes the occurrence corresponding to $f_{i-1}$ of measure $>\lambda_{m(i-1)}$.
(5) turning in $W$ the image of any long occurrence of $A$ to the right of $u_t$ keeps $\Lambda_r(f_t)\le\lambda_{m(t)}$.
A sequence with this witness certifies the side $f_1$ of the immediate neighbour $u_1$ to the right of $u_0$. Certification to the left is defined by inversion.
An un-certification sequence satisfies (1), (3), (4), and (2$'$), (5$'$) in which the inequality for $f_t$ is reversed.
For clarity, $W$ is obtained by turning exactly the selected members of the list. The inequalities for the terminal member in an un-certification are strict $>$ both before and after every allowed further turn. For each occurrence minimize the two side lengths over certified neighbour choices, independently for the two sides. The shorter minimum wins. At equality use the marked degree-lexicographic comparison of the two readings of the cyclic relator cut at the midpoint of the initial marks, as in \cite[\S2.1]{III}. More explicitly, if the midpoint and antipode cut $a^n=u_0d v_0^{-1}c$ with centre letters $c,d$ (empty between letters), put
\[
 \mathcal S(x,c,d)=\{x,x^{-1},cx,xd,x^{-1}c^{-1},d^{-1}x^{-1}\}.
\]
Keep if the least word of the symmetric difference of $\mathcal S(u_0,c,d)$ and $\mathcal S(v_0,c^{-1},d^{-1})$ belongs to the first set. Use length first and then lexicographic order with $x_1<x_1^{-1}<\cdots<x_m<x_m^{-1}$. Put $\D(A)=A_{T(A)}$ where $T(A)$ consists of the occurrences whose complements win.

\begin{lemma}[Certification and ceiling, $5.17^*$ and $5.19^*$ \new]\label{lem:ceil}
For $A\in\Fam$ the decided side of every essentially non-isolated neighbour is certified from the given occurrence. All readings of rank $r$ in $\D(A)$ have measure $<H+31$, and for $n=335,333$ they have measure $<h+31$.
\end{lemma}
\idea Failure of certification gives an un-certification by \cite[Lemma~4.14]{III} with $n+104\le2U$. At length one use the terminal test, at greater length the toggle at index two. Both give a reading $>U$ of the decided side. Every reading of that side is $>U-42$ and every opposite reading is $<n+20+42-U$. Since $2U\ge n+104$, even the smallest decided reading would exceed every opposite reading, a contradiction.

The actual adjacent choices are therefore admissible, with isolated neighbours omitted since their bits do not affect either reading. Let $x$ be the actual winning length in periods and $y$ the opposite length with the same neighbours. Then $x<y+42$ and $x+y<n+20$. For the integral improvement, if $x\ge h+31$, the minimum winning reading is $>h-10$ by Lemma~\ref{lem:i2}. Thus $y>h-10$, giving $x+y>n+20$. A reading outside the tracked family is shorter than $\theta+42$ periods by the untouched interval argument below.

\begin{lemma}[One neighbour, $N4^*$ \new]\label{lem:n4}
For consecutive essentially non-isolated $u,g$ of $A\in\Fam$, if $\Lambda_A(g)+21\le U$, the pair certifies keeping $g$ from $u$ in one step, on either side.
\end{lemma}
\idea Minimize the kept length by choosing the bit at $u$, keeping it on equality. The reading is at most $U-21$. Only the other neighbour can increase it and the increase is $<21$. This proves the terminal test in place of the two-face estimate in \cite[Lemma~4.26]{III}.

\begin{lemma}[Single turn and the integer test AT \new]\label{lem:at}
If $A,B\in\Fam$ and $A\mapsto_q B$ is a turn with $q\ge11$, then $\D(A)=\D(B)$. In a family word a long occurrence of measure $\le H-52$ is kept and one of measure $\ge H+52$ is turned. An occurrence of measure $\ge m$, $m$ integral and $2m\ge n+102$, is always turned.
\end{lemma}
\idea Use the correspondence, deletion and alignment argument of \cite[Lemmas~4.12, 4.16--4.22]{III}. Here $q\le n-w<n-31$, so the turn has Type~2. Its inverse remainder exceeds $w-20$ periods. The prolongation has measure at most $n-w$ in $B$ and greater than $n-q-20$, so $q>w-20$ as well. Both actors are long. The positioned return matches the lists with the actor bit exchanged. For a member that falls below cutoff with the kept choice, property (P) says that all kept readings are at most either threshold and all turned readings exceed both. For $U=n-115$ the bounds are $<53+42=95$ and $>n-20-95$. At $333$ the contrapositive of Lemma~\ref{lem:i2} at $k=\theta$ gives $<\theta+41$ and $>n-20-\theta-41=U$. All such members can be deleted before comparing decisions. The extremal overhangs for a tie use $2U\ge n+104$, so the midpoint cuts correspond, exchanging the two arcs at the actor. For the real tests compare the original reading with its opposite using the sum bound and the $42$ variation. For the integral upper test the minimum kept reading exceeds $m-41$, whereas the initial opposite reading is $<n+20-m$. Lemma~\ref{lem:i2} bounds every opposite reading by $<n+61-m\le m-41$. This proves AT. In particular at $333$, $2\cdot218=436\ge435$.

\subsection{Descent and comparison of classes}
Suppress $r$ in $\SCan$. Two words of $\SCan_\kappa$ are related by $\sim$ if connected by a chain of turns of measure at least ten through $\SCan_K$ (ART, Definition~6.1). A common descendant is a word of $\SCan_{n-73}$ reached on each side by turns of measure at least $\dd$. The two relations serve different purposes. A run is the sequence of seam turns of \cite[Lemma~4.4]{III} with threshold $\vartheta_1$ at step zero and $\vartheta_0$ thereafter. In ART, Definition~6.5, we form the product only on
\[
 (\SCan_K\times\SCan_\kappa)\ \cup\ (\SCan_\kappa\times\SCan_K).
\]
Use the inverted run for the reversed order, inverting the factors and exchanging them. At each excessive step turn the unique maximal occurrence above the current threshold. The run terminates at a word bounded by $p_e$, and all turns except possibly the last exceed $n-31$. The run end is the word before descent to $\SCan_\kappa$. In comparing two runs we retain the original products, the flank bounds and the endpoints on every suffix, including the stopped suffix of length zero. This condition is preserved under interchanging the runs, continuing both in the common-turn case, and recursing on the second continuation and the stopped first run.

\begin{lemma}[S and the descent comparison $P^*$ \new]\label{lem:structure}
Let $A\in\Fam$. In $A_\sigma$ each maximal occurrence of measure $\ge\dd$ is $g^\sigma$ for a unique long occurrence $g$ of $A$, when the full family is followed. A turn of any tracked image toggles its bit. Thus paths from $A$ by turns of measure at least $\dd$ stay among the $A_\sigma$. Two members $A_{\sigma_i}\in\SCan_\kappa$ are $\sim$-equivalent. Any two $\kappa$-bounded words reached by such paths from $E\in\Fam$ give one class. This holds also for paths from $E$ if there is a preliminary turn $E\mapsto_q E'$ with $E'\in\Fam$, $11\le q<n-31$ and $n-q-20\ge\theta$.
\end{lemma}
\idea Between consecutive turned images one sees part of a side, a literal subword of $A$, and part of another side. A distinct occurrence meets the two images in fewer than eleven periods each and the two sides in fewer than ten each. More than $\dd-42=\theta$ periods remain in the literal subword. At an end omit the missing charges. Prolong back in $A$ and use overlap uniqueness. This proves the assertion on a path by induction, using the reverse turn for an image already turned. Toggle the symmetric difference from left to right. At the moving cut each tracked reading differs at most at one face from a bounding endpoint and stays below $\kappa+21$. All others are shorter than $\dd$. In the last assertion the inverse hat is long, so the path back to $E$ is included. This gives the family versions of ART, Corollary~4.74 and Lemma~4.75.

\emph{Bounded descent.} For $\lambda\le\mu_2\le\mu_1\le n-73$, a word of $\SCan_{\mu_1}$ reaches $\SCan_{\mu_2}$ by turns of measure $>\mu_2-21$ through $\SCan_{\mu_1+21}$. Reserve $73$ suffices for turning and tracking here. Decisions still require the family bound. Visit the original long list in order, turning exactly when the present measure exceeds $M=\mu_2-21$. Only the left face could have changed, so the measure is at most $\mu_1+21\le n-52$. A turn leaves a remainder longer than $32$ periods and a reading below $n-M+20\le M$ by $2\mu_2\ge n+62$. A skipped reading is already at most $M$. Only its right face can change thereafter, and untracked readings cost less than $\dd<M$.

\emph{From common descendants to classes.} For every exponent under consideration, orient the original product with bounds $K,\kappa$. The same crossing argument applies to each run end $E$ above $K+21$. The unique preliminary turn takes it to a word of bound $K+21\le n-w$, and its inverse has measure $>n-p_e-20=H-113$, hence is long. For a smaller end use $E$ itself. Thus any two paths from $E$ of measures at least $\dd$ ending in $\SCan_\kappa$ give the same class by Lemma~\ref{lem:structure}. In the preliminary case prepend the tracked inverse from the family word to $E$ to both paths. Only this initial inverse need be merely long.

A common descendant may have bound $n-73$ outside the family domain. Descend from it to $\kappa$ by turns above $\kappa-21=H+20>\dd$ and append this same tail to both paths. At each original run end compare the extended path with that end's own descent to $\kappa$. Both product classes therefore contain the common final word. See Paper~IV, Lemmas~{4.19}--{4.22}, in particular Lemma~{4.20}.

\begin{proposition}[Single-rank reduction \new]\label{prop:single}
The map $\can_r$ of ART, Definition~6.21, factors through $\can_{r-1}$, commutes with inversion and takes equal values exactly on equal classes in $G_r$. It agrees with $\D$ on $\SCan_{n-\dd}$. Its image is bounded by $\capC$ with the strict convention of Section~\ref{sec:route}. A word is in the image precisely when it belongs to $\SCan_{n-106}$ and is fixed. Every image word has empty turned set.
\end{proposition}
\idea We indicate the three comparisons in \cite[Lemmas~4.1, 4.8 and~4.11]{III} that change. They prove class constancy before using a canonical flank at rank $r$.

\emph{Run ends.} For two such suffixes starting a turn of measure $>H-10$ apart, we join their ends to a common $(n-73)$-bounded word by turns of measure at least $\dd$. Induct on the sum of the remaining lengths. If the first run stops, follow the given turn and the second run. If both use the given site, the paths coincide up to the first stop by uniqueness. At any meeting at an endpoint, extend to the later end and append its own descent. From $333$ we have $p_e\le n-73$.

Otherwise let $w$ be the first actor and $u$ the distinct linking actor. Uniqueness gives $H-10<\Lambda_r(u)\le p_e$. If $\Lambda_r(w)>n-31$, its transported measure exceeds $n-52>p_e$, forcing the second head. Orient the resulting link above $H-10$, reversing any turn of measure $11\le q\le H-10$ since its inverse exceeds $n-q-20$. Recurse on the shorter suffixes. Otherwise the first run stops after $w$. The square transports $u$ above $H-41$ and $w$ above $K$. If the second run stops immediately, use the continuation below. If its head is the transported $w$, follow its remaining suffix. For a different head above $n-31$ reverse $u$. Coincidence gives equal starts, and otherwise transporting this head back above $n-52$ identifies $w$. Recurse with the first suffix stopped. For a different head at most $n-31$, the transported $w$ has measure in $(K,p_e]$. The second square gives measures $>K-31$ and $>K$, so the same continuation applies.

\emph{The other common descendants (C2).} Suppose one run has stopped. Compare the first output of the other with the result of the transported turn, both in the direct square and after the third turn. For $n\ge333$ put $\mu=n-73$ and $M=\mu-21$. All readings above $M$ in the first output cross one cut. Hence one flank of the transported occurrence is $M$-bounded. Orient it on the left. The transported measure is $>114$ and $\le K+21$, the remaining inverse piece exceeds $53$ and its hat is bounded by $M$. Following the occurrences above $M$ from the light flank, the next change costs $<21$ on the finished side. This gives a path to $\SCan_\mu$ by turns above $M$. Append the same path on both sides of the square.

\emph{Transport by a letter.} For the actual $\kappa,\lambda$ flanks take comparison cap $b=n-85$ from $337$, and $b=n-74$ at $335,333$. Thus $H+83\le b$. Transport back across the letter using \cite[Lemma~4.9]{III}. Every continuing turn above $n-31$, including the last, transports above $n-42>H+103$ and thus forces the next step. For the smaller terminal turn the output costs at most $K$ and its product with the letter at most $K+10$. Use this as base if the other run turns and the word just before its transported edge as base if the other run stops. In the stopped case an excess over $b$ must be the transported turn. Its measure is at most $p_e$, so the inverse is long and the preliminary comparison applies.

If the first run stops at $Z$, put $W=\can_{r-1}(Z\cdot x)$ for the letter $x$. Except for the extension $y$ of one crossing $z$ all readings cost at most $H+83$. Up to $b$ compare from $W$ directly. For $b<\Lambda_r(y)\le p_e$ use the turn of $y$ only for the base comparison. Its hat has measure between $H-113$ and $n-b+20\le105$, and the attachments cost at most $K,H+73$. If $\Lambda_r(y)>p_e$ and exceeds $b$, the second run turns it first. Here $K+21<\Lambda_r(z)\le p_e$. Turn $z$ first at $Z$. More than $H+72$ periods survive multiplication by the letter, identifying $y$ and giving $\can_{r-1}(Z^z\cdot x)=W^y$. Both turned words have bound $H+63$. Descend afresh from $Z^z$ to $\kappa$ and transport the tail from $W^y$, with measures $>H+20-11>\dd$. This gives equality of classes.

For invariance under the relators in ART, Lemma~6.17, for $a_0^n=UY$ of rank $i<r$ with $2|U|\le n|a_0|+1$, divide $U$ into three pieces of at most $a=\lfloor(n-184)/2\rfloor$ periods each. Indeed $6a\ge n+1$. For each piece the rank-$(i-1)$ triangle leaves three free parts and one periodic part of either orientation. A higher root reads fewer than ten periods in each free part and at most two on the periodic part. Lift the pieces by IH~4 ($40+a\le H-52$) and glue twice at rank $r-1$. The three bounds $32$ and the two sides give $3\cdot32+20=116$. For $i=r$ the same-rank prefix test is $\lceil n/2\rceil+40\le\kappa$ and the whole power turns to the identity. This completes the class comparison before using the new image estimate. Take the direct decision on a $\lambda$-bounded representative of the class. In the evaluation domain, descent to $\lambda$ uses turns above $H+10$ through the bound $n-\dd+21=n-w$. Thus single-turn invariance identifies the decision there. Idempotence and $\capC\le\lambda\le n-106$ give the fixed-word test. A first selected member in a fixed word would leave over $w-20-21=33$ periods of the inverse remainder with displacement less than ten, giving more than $23$ common periods of opposite orientations. For the complete construction see Paper~IV, Lemmas~{3.6}, {4.6}, {4.7}, {4.19}, {4.22}, {4.26}, {4.29} and~{4.1}.

The fixed-word argument of \cite[Lemma~4.24]{III} gives the empty turned set. This establishes IH~1, 2, 4 and 6--8. IH~3 and 5 follow from the root conditions and the overlap bounds, and IH~9 follows by ART, Corollary~6.28.

\section{Product data, the middle and windows}\label{sec:red}
From now on $r\ge2$. We use \cite[\S2.3]{III} with the constants of Table~\ref{tab:const}.
\subsection{Product data and the middle}
\begin{definition}[Product data and prefix data \old]\label{def:data}
Let $A,B\in\Can_r$, let $A''$ be a prefix of $A$, $B''$ a suffix of $B$, and $E$ a word that is $\tau$-free modulo rank $r-1$, such that $Z=A''EB''\in\Can_{r-1}$ and $C=\can_r(Z)\ne Z$.
These are \emph{product data} $(A,B;A'',E,B'')$ if there are \emph{witnesses} $A_0,B_0\in\Can_r$ whose chosen canonical triangle $(E_1,E_2,E)$ of rank $r-1$ gives $A_0=A''E_1X$, $B_0=X^{-1}E_2B''$ and $\can_{r-1}(A_0\cdot B_0)=A''EB''$ (IH~10 for rank $r-1$).
They are \emph{prefix data} $(A_1;A'',E)$ if $B''=1$ and there is a prefix $A_1$ of a word of $\Can_r$ with $A_1=A''E_1$ and $\can_{r-1}(A_1)=A''E$ for a canonical triangle $(E_1,1,E)$ of rank $r-1$ (IH~12 for rank $r-1$).
\end{definition}
If both descriptions apply we use prefix data for the decomposition of a window.
\begin{definition}[The middle \old]\label{def:middle}
Let $P$ be the longest common prefix of $C$ and $A''$, and let $Q'$ be the longest suffix common to $B''$ and the word left after deleting $P$ from $C$. Then $C=PM_3Q'$, and $M_3$ is the \emph{middle} of $C$ (in ART, Proposition~7.19, $C=A_1'M_3B_1'$).
\end{definition}

\begin{definition}[The statement on the middle, cf.\ ART, Proposition~7.19 \old]\label{def:som}
For this assertion alone allow $C=Z$ in both kinds of data. Theorems B and C continue to require $C\ne Z$. For all product data and all prefix data there are a prefix $P$ of $A''$, a suffix $Q'$ of $B''$ and a word $M$ which is $\tau$-free modulo rank $r$ with $\can_r(Z)=PMQ'$. And if this holds with $P=A''$ and $Q'=B''$, then $\can_r(Z)=Z$.
\end{definition}

\subsection{Windows and marked occurrences}
\begin{definition}[Window \old]\label{def:window}
Let $V\in\Cycl_{r-1}$ be primitive with $V^n\notin\Rel_1\cup\dots\cup\Rel_r$. A \emph{window} is an occurrence of $V^\tau$ in the middle, $M_3=LV^\tau R$. It starts at $q=|PL|$ and ends at $q'=q+\tau|V|$, positions being those of $C$. A window \emph{contains a long occurrence properly} if some long occurrence $u$ of $C$ satisfies $q<\st(u)$ and $\st(u)+|u|<q'$. A word $V$ is \emph{cyclically $(\tau+1)$-free of rank $r$} if no cyclic shift of $V$ contains $c^{\tau+1}$ with $c$ a root of rank $r$.
\end{definition}
Every long occurrence of $C$ counts in this definition, also one that does not come from a long occurrence of the word from which $C$ is computed.

\begin{definition}[Marked cyclic shift and marked occurrences, cf.\ ART, Remark~7.8 \old]\label{def:marked}
A \emph{marked cyclic shift} of $V$ is a cyclic shift $V_0=wG$, starting at the position $h$ of $V$, with
\[
w=a^ma_0,\qquad m\ge\tau,\qquad a=a_0a_1\ \text{a root of rank } r,\qquad a_1\ne1,
\]
such that $G=1$ or the central $w$ in $GwG$ is maximal as a fractional power of $a$.
Put $z_j=q+(h\bmod|V|)+j|V|$. The \emph{marked occurrences} of the window are the occurrences of $w$ at the positions $z_j$ contained in the window.
\end{definition}
ART, Remark~7.8 (with $V_0,G$ in place of $C_0,C_1$), asks that $w$ be a maximal occurrence of rank $r$. Our condition refers to the one root $a$ and is weaker, so the statements below, which hold for every marked cyclic shift, are not weaker than ART's.
The nine \emph{designated} marked occurrences $z_0,\dots,z_8$ always lie in the window, in the block $V_0^9$ starting at $z_0$, so $C[z_j,z_{j+l}+|w|)=V_0^lw$ for $0\le j\le j+l\le8$. The occurrence at $z_9$ lies in the window if and only if $(h\bmod|V|)+|w|\le|V|$.
\begin{lemma}[Existence of marked cyclic shifts \old]\label{lem:exmarked}
Let $V$ be primitive and cyclically reduced, $V^n\notin\Rel_1\cup\dots\cup\Rel_r$.
\textup{(a)} If $V$ cyclically contains $c^k$ for a root $c$ of rank $r$ and $k\ge\tau$, then $V$ has a marked cyclic shift with $m\ge k$.
\textup{(b)} If $V$ has a marked cyclic shift, it has one with $m\ge\tau+1$, or $V$ is cyclically $(\tau+1)$-free of rank $r$.
\textup{(c)} If $r\ge3$ and $V\in\Cycl_{r-1}$, then $V$ and $V^{-1}$ have marked cyclic shifts.
\textup{(d)} If $r=2$, either $V$ cyclically contains $c^\tau$ for a root $c$ of rank two, and then $V$ and $V^{-1}$ have marked cyclic shifts, or $V$ cyclically contains no $\tau$-th power of a root of rank two.
\end{lemma}
\idea As for \cite[Lemma~20.3]{III}, extend the given power on its line round the cyclic word up to one lap. Either that lap is exhausted or there are blocking letters on both sides. For rank at least three apply ART, Lemma~4.7. Thus we may impose the extra alternative of Theorem~C when choosing a mark.

\section{Selecting the word at the seam}\label{sec:seam}
Fix $d=d_B$ or $d_C$, $\kappa_0=n-d$. A heavy occurrence here means a maximal occurrence of rank $r$ of measure $>\kappa_0$. Start the seam sequence with flank bound $\capC$, using $\capC+21$ at step zero and $\capC+40$ thereafter. At each step turn the unique maximal occurrence above the current test if there is one. The later bound permits a middle which is $40$-free of rank $r$. In Theorem~C the data are called prepared precisely when $Z\notin\SCan_{\kappa_0^C}$.

\begin{lemma}[Selection at depth $d$ \new]\label{lem:seam}
For product or prefix data one can choose $X=L_0Q_sR_0$ in $\SCan_{n-\dd,r}$ with $\D(X)=\can_r(X)=C$, where $L_0$ is a prefix of $A''$ and $R_0$ a suffix of $B''$. Outside the exceptional configuration described below, $X\in\SCan_{\kappa_0}$ and one of the following holds.
\begin{enumerate}
\item $X=Z$, $Q_s=E$, with the original ends.
\item The data are product data and $X$ is the result of turning a maximal $u=xQ_uy$ of period $\sigma$ in $PuS$. Here $Px$ is a prefix of $A''$, $yS$ a suffix of $B''$, $L_0$ a prefix of $P$, $R_0$ a suffix of $S$, $|Q_u|<40\sigma$, $|x|,|y|\le\capC\sigma$ and $|u|>\kappa_0\sigma$. The middle $Q_s$ is $(20+d)$-free of rank $r$ and has the form $DF\rho G_s$, where $D,F,G_s$ are empty or side pieces, $F$ or $G_s$ is empty and $\rho$ is a fractional power, possibly empty. In particular $|x|+|y|>(\kappa_0-40)\sigma$. An extra covering turn may have an empty end contribution.
\end{enumerate}
The exception occurs at the end $Z_N=L'QR'$ of the seam sequence when a heavy occurrence meets only part of the middle. After absorbing an old suffix into its flank, the only case to treat is
\[
 Q=D_3v'E_3,\quad |v'|<11|b|,\qquad
 x=x_LD_3v'e,\quad 1\ne e\text{ a proper prefix of }E_3,
 \tag{$\alpha$}
\]
or its reflection. Here $b$ is the root of the last turn and $x_L$ a suffix of $L'$. There is a unique heavy occurrence $x$ and $\kappa_0<\Lambda(x)<\capC+31$.
\end{lemma}
\idea The seam entrance and the three shapes of a turn are those of \cite[Lemmas~5.2--5.6]{III}. When $Z$ is already bounded take $X=Z$. This includes prefix data by $\capC+10\le\kappa_0$. For
\[
 \capC+40-\kappa_0=(2d+142-n)/2-\delta<0,\qquad
 \delta=\begin{cases}0& n\ge337,\\1/2& n\le335,\end{cases}
\]
take the first bounded word as in \cite[Lemma~5.7]{III}. This occurs at $373$ for C and at $375$ for both B and C. Use the turn and the split $(Px,Q_u,yS)=(L'_s,Q_{a,s}Q_{b,s},R'_s)$ of the selected step in these cases. At zero $Q_u=E$ and both unused ends vanish. At positive index both ends shorten and $|u|>(\lambda+40)\sigma$. This alternative is not required of an extra covering turn. The needed inequalities are $\dd\le d$ and $2d+82\le n$. In the opposite regime the first turn crosses the seam by the entrance estimate and each later turn is above $\kappa_0$. Stop at $Z_N$ if bounded. Otherwise its middle has at most two side pieces and one short periodic part. When the heavy occurrence covers the whole middle, turn it once more. The other readings are bounded by the flank bound plus $21$ and the inverse line by the deficit plus $20$. Use the three shapes with parameter $d$. All selected bounded words evaluate to $C$ by Proposition~\ref{prop:single}.

Here are the details of the last distinction. Two side pieces alone add less than $20$, a short high remainder less than $11$. For the two-side or single short remainder alone, $\lambda+20<\kappa_0$, even $217.5<218$ at the floor. In Types~3 and~4 and the retained suffix case the spelling is $Q_1Q_2f$ with $|f|<20|b|$. The preceding seam occurrence exceeds $(n-31)|b|$, so its right part exceeds $(n-31-\capC-40)|b|>20|b|$. Thus $fR'$ is an old suffix. With it as right flank the heavy occurrence crosses both cuts, and one turn suffices. In the remaining Type~2 case a partial intersection with $v'$ costs $<11\min(|b|,|c|)$ for the root $c$ of $x$. Containment on the same line would give a short prolongation. Since $D\ge21$, $x$ must pass both $D_3$ and $v'$ and enter $E_3$. Two heavy occurrences entering from opposite ends would share more than $(D-10)\max(|c|,|c'|)$ letters. Indeed, subtract just the first side from the portion beyond each flank. This contradicts the overlap bound $<2\max(|c|,|c'|)$. Two entering from one side already share the first $D$ periods in units of the shorter root. Finally $10+11+10=31$ gives the upper bound. The interval of possible excess has width $31-D$, equal to $9$ at $335$ and $10$ at $333$.

For $357\le n\le375$ in B and $355\le n\le375$ in C this is the whole selection at the seam. The inequality $\kappa_0<\capC+31$ ends at $355$ for B and $353$ for C. From $337$, increasing $n$ by two adds one to $D$, to $U-\capC$ and to $n-85-\vartheta_1$. It adds two to $2L-n-62$ and to $n-2d-104$. The differences $U-L$, $n-U$ and $n-L$ are constant. The remaining comparison that reverses direction is precisely the displayed half-integer. At $377$ the selector agrees with that of Paper~III. See Paper~IV, Lemmas~{5.10} and~{5.13}.

\begin{lemma}[The two inputs in case $\alpha$ \new]\label{lem:alpha}
For B, turn $x$ and, if necessary, the unique new heavy occurrence $x_2$ on the right. The resulting $X$ has bound $\kappa_0^B$ and the selected ends of Lemma~\ref{lem:seam}. Its middle has a single fractional piece with at most two side pieces on one side and at most one on the other, or has the form
\[
 D_3^x\rho_1D_3^{x_2}\rho_2E_3^{x_2},
 \qquad |c_2|\ne|c| ,
\]
with $\rho_1,\rho_2$ on the lines of the two complements, of periods $|c|,|c_2|$. In the latter case $X\in\SCan_{\capC+21}$. In the former case the single fraction exceeds $n-\capC-51$ periods. For C take $X=Z_N$ itself, oriented as in $(\alpha)$. Retain the selected ends and actual last turn with $|u|>(n-31)\sigma$. Every excessive reading lies in $x$, so $X$ is $(\capC+31)$-bounded. The kept portion of each decision block exceeds $\theta$ periods, including the block at $x$.
\end{lemma}
\idea In B let $q_r$ be the suffix of $E_3$ after $e$. If its input side $E_2^x$ has $|E_2^x|\ge|q_r|$, one has the ordinary middle. Otherwise write $q_r=E_2^x q''$. Its remaining suffix $q''$ adjoins $E_3^x$. The only possible second excess contains $E_3^xq''$ and extends into the right flank. The cuts at both ends force it past the adjacent side. Two candidates coincide by their common eleven periods. Equal periods at this step would allow less than one period in the first fraction and less than twenty on the sides, contradicting $D\ge21$. For unequal periods use
\[
 o<\min\{11\min(p,p'),\,p+p'-\gcd(p,p')\}.
\]
This is the short-root refinement used whenever $(\alpha)$ occurs. It suffices to distinguish the two lengths. Turning the second excess leaves the two fractions separated by a side. The outside readings are bounded by $\capC+21$, and a different line cannot cross either long remainder. By heaviness the inverse hat is $<d_B+20$. In the order $\rho_2,\rho_1$ the two remaining lengths exceed $n-\capC-51$ and $n-\capC-72$ periods, respectively $85,64$ at $333$. At $335$ the two lower endpoints are $86,65$. Reverse the columns for the reflected input.

In C the deficit of the last seam turn is $<31$ periods. The sole heavy occurrence turns by Lemma~\ref{lem:at} with $m=\kappa_0$ and lies below $\capC+31$. Let $K_0$ be the measure of the prolongation of $x_L$ in $A_0$. It exceeds $\kappa_0-31$. The fixed operand has empty turned set. Its active neighbours are certified kept by Lemma~\ref{lem:ceil}, and isolated neighbours can be left off. Its minimum must drop from $K_0$ by more than $2K_0-n-20$. Thus both neighbours are used and the left change is a strict shrinkage. Splice at the common tenth in positions $30|c|$ to $40|c|$ of $x_L$ and use IH~8 at rank $r-1$ to transfer this left offset to $Z_N$. The carrier when turning $x$ has measure at most its initial measure. Hence after both side trims and the next facing turn more than $n-(\capC+31)-20-21$ periods survive. In the ordinary spelling the analogous bound uses the preceding face, the two sides and the following face, leaving strictly more than $115-21-20-21=53$ periods at the floor.

The heavy member with its blocker cannot lie in a common prefix or suffix with a canonical operand by the ceiling. The left bound of a positive arm ends by $p_1<|L_0|$, whereas $x$ enters the middle. The right bound ends at or beyond $p_2>|L_0Q_s|$, even when it contains $p_2$, whereas $x$ stops inside the middle. Here $p_1,p_2$ are the cuts of Section~\ref{sec:price}. For the reflected case apply the entire assertion to the inverse product before ordering the turns. In $X^{-1}=R'^{-1}E_3^{-1}(v')^{-1}D_3^{-1}L'^{-1}$ the initial flank $R'^{-1}$ comes from $B_0^{-1}$. The inverted crossing passes through $E_3^{-1}(v')^{-1}$ and stops inside $D_3^{-1}$. For the swapped inverse pair transport the chosen triple at each lower rank and the spelling of each turn. In particular the reflected order uses those choices throughout. This partial crossing is prepared since selection would otherwise have stopped at $Z$. Its common-end guard cannot be the heavy member, and an inverse guard would have measure $<31+20<\theta$. For both B and C evaluation follows from the class and the evaluation domain. See Paper~IV, Lemmas~{5.11}, {5.12} and~{8.1}--{8.3}.

\section{Comparing translates in a sequence}\label{sec:faces}
In a word $\mathrm{Pre}\,V^N\mathrm{Post}\in\Fam$ with $V$ primitive take consecutive long occurrences $y_0,\ldots,y_t$ of a certification or un-certification to the right. Put $\pi_i=\st(y_i)$. A periodic shift is a translate by $v=|V|$ with both blocking letters inside the periodic word. Write $K_y(a,b)$ and $T_y(a,b)$ for kept and turned readings in periods when the neighbour bits are $a,b$. By additivity
\[
 K_y(a,b)=\Lambda(y)+L_y(a)+R_y(b),\qquad L_y(0)=R_y(0)=0.
\]
A face matches when the whole junction of Corollary~\ref{cor:marks} translates, including the intervening text, both phased lines and the indicated endpoints. On the left include the last $32$ periods of the predecessor through the end of the member. Reflect this requirement on the right. For interior translated pairs proper containment in the power supplies these data. Thus the corresponding end functions agree.

\begin{lemma}[ART $7.4^*$ \new]\label{lem:face}
Let $1\le i,j<t$ and let $y_i,y_j$ be occurrences of the same word on the same phased line up to translation. If the first is kept and the second turned, with respective neighbour bits $(a_i,b_i)$ and $(a_j,b_j)$ in the same certification or un-certification witness, then
\[
 \lambda_{m(i)}+\lambda_{m(j)}<n+20+\Delta,\qquad
 \Delta=L_{y_i}(a_i)-L_{y_j}(a_j)+R_{y_i}(1-b_i)-R_{y_j}(1-b_j).
\]
A matched bracket is zero for equal bits and $<21$ otherwise, or $<11$ for equal root lengths. An unmatched bracket costs less than the sum of the two face bounds.
\end{lemma}
\idea Toggle each successor. The two strict tests give lower bounds for $K_{y_i}$ and $T_{y_j}$. Turn $y_j$ last to bound $T_{y_j}<n+20-K_{y_j}$ at the toggled bits. The original lengths cancel. This replaces the unrestricted equality test of \cite[Lemma~6.6]{III} in the following applications.

\begin{lemma}[ART $7.4^{**}$ \new]\label{lem:face2}
Suppose $k\ge1$, $2\le i$, $i+k+2\le t$, and for $j=i-1,i,i+1$ the member $y_{j+k}$ translates $y_j$ by $v$, all six strictly inside the power. Then $m(i)=m(i+k)$.
\end{lemma}
\idea In the three-member comparison of \cite[Lemmas~6.5, 6.7 and~6.9]{III}, $y_{j+k}$ translates $y_j$ for $j=i-1,i,i+1$, $2\le i$, $i+k+2\le t$. The desired conclusion is $m(i)=m(i+k)$. Assume the contrary. The central test is mixed, with two matched faces. Matching uses both the side functions and the translated junction of \cite[Lemma~3.5(b,c)]{III} with Corollary~\ref{cor:marks}. After it, the inner bracket of each outer test vanishes. A matched outer face costs $<21$. An unmatched one costs $<42$, reduced to $<32$ when one contribution has absolute value $<11$. The three states then agree, so the central readings agree. The strict and weak tests place the readings in the corresponding intervals. The intervals $(\lambda_{m(i)}-21,\lambda_{m(i)}]$ are disjoint for distinct labels.

Here is the order of the comparisons, with offsets counted from the indicated start. In each line the mirror uses inverse coordinates.
\begin{center}\small
\begin{tabular}{@{}lll@{}}
\toprule
configuration & tests in order & upper bounds on $\Delta$\\
\midrule
five consecutive & $(q+1,q+2),(q+2,q+3)$ & $22,22$\\
four consecutive & $(2,3)$ then $(1,2)$ & $22,32$\\
indices $1$ through $5$ & $(2,4),(3,5),(1,3)$ & $42$ (mixed or high)\\
third shift, step one & $(1,2)$ & $22$\\
four shifts, second placement & $(j+4,j+6),(j+3,j+5)$ & $42$ (mixed), $21$\\
marked chain, step one & $(1,2),(2,3),(0,1)$ & $22,22,32$\\
four equal words & $(g_1,g_2),(g_0,g_1)$ & $22,32$\\
\bottomrule
\end{tabular}
\end{center}
For indices $1$ through $5$ the labels are $U,L,U,U,L$. For five available shifts starting at $q$, translation through offset $3k$ follows by following consecutive members as far as the fifth shift. Take centres $q+2,\ldots,q+2+k$ when $k\ge2$, since $k+4\le3k$. This also treats the marked chain with $3k$ available offsets. With four shifts starting at $j+1$ use $j+3,\ldots,j+3+k$ for $k\ge4$. These equalities give a forbidden overlap. For $k=2$ the interior equality at $j+3$ leaves, at the boundary, only the possible low pair in $LxLyL$, $x\ne y$. This would give three consecutive low labels.

For $k=3$ the interior equalities at $j+3,j+4,j+5$ leave $LxyLzyLz$, $x\ne z$. If $x=U$ the string is $LUULLULL$, with two equal pairs starting five places apart. If $x=L$ it is $LLULUULU$, $j$ even. Compare $(j+5,j+8)$ and $(j+6,j+9)$, both containing a high label. Propagation gives equality at $(j+7,j+10)$ and hence label $U$ at $j+9$. This gives an equal pair starting at the even index $j+8$. The propagation and the remaining placements are those of \cite[Lemmas~6.10--6.14]{III}. In the marked chain of step one both boundary brackets are $<11+21$ even if the next member fails to translate.

Consequently $2L\ge n+62$ suffices down to $333$. Details of the ordering are in Paper~IV, Lemmas~{6.6}, {6.9}, {6.11}--{6.14}, {6.16} and~{6.26}.

\begin{lemma}[Four consecutive shifts, F \new]\label{lem:f}
Let $V$ be primitive and not a root of rank $r$, and let the word of the sequence be $\capC$-bounded with $q_0=|\mathrm{Pre}|$. Suppose for odd $j$, $j+4\le t$, the members $g_i=y_{j+1+i}$, $0\le i\le3$, are one word $u$ of period $p$ at starts $p_0+iv$. Suppose
\[
 0<p_0-q_0\le v,\quad \en(g_3)<q_0+Nv,\quad
 |u|<2v,\quad \pi_j\le q_0,\quad m(j+2)=m(j+3).
\]
Then $Q=|u|>84p$ and $p_0-q_0<\pos{v-Q}+41p$, where $x_+=\max(x,0)$.
\end{lemma}
\idea The first three choices agree by the last line of the table. Write $G=U-L$. If turned, the right difference $d_0$ lies in $(0,10.5)$. The two left contributions differ by more than $G-d_0>11$ since $G\ge21.5$. At left distance at least $41p$ the preceding junction either matches with difference $<11$ or is isolated, excluding its strict test. The length estimate is $Q/p>n-L-51.5\ge84$. If kept, the common middle threshold lies in $[\Lambda(u),\Lambda(u)+R(1))$ with $0<R(1)<10.5$. Since $Q/p\le\capC\le\lambda$ and $U-\lambda-10.5\ge11$ this threshold is low. The preceding high test needs a left contribution $>G-10.5$, again impossible at distance at least $41p$. Now $Q/p>L-10.5>84$. The distance is measured after removing the positive gap $(v-Q)_+$ as in \cite[Lemma~6.24]{III}.

\section{Long occurrences in a window. Proof of Theorem B}\label{sec:high}
Put $v=|V|$. Select $X$ for B as above. Write $\Sigma=\mathcal T(X)$ for the selected sites, where the complement wins. Their images form the reverse turn set $\Sigma_C$. These reverse actors undo the turns, whereas $\mathcal T(C)=\varnothing$ by canonicality. A source is a positioned long occurrence of $X$. A long preimage of a long occurrence in $C$ is obtained by undoing the selected sites, remaining long for every reverse subset. For a forward subset $\delta$ undo just the images of selected sites outside $\delta$. Cancel the common turns in reverse order at their protected blocks. At a bystander the two identifications retain nested prefixes on the left or nested suffixes on the right. The shorter contains eleven periods by the protected interval. This identifies each maximal reading for every further subset. A persistent source need only stay long through the initial segments of the ordered forward turns. The reverse construction of \cite[Lemmas~3.4 and~6.20]{III} uses the bare return $\beta=d_B-20$. In fact $\beta-42\ge\theta$. For a selected site in a canonical flank the bare return exceeds $n-\capC-20$.

Every intermediate word $W_j$ belongs to $\Fam$. Indeed, apply integral loss at $n-d_B$ to each label still unturned. Its measure is $<n-d_B+41\le n-w$. Each already turned label is still unturned in the reverse walk from $C$ and costs at most $\capC+42\le n-w$. Untracked readings are below $\dd$.

\begin{lemma}[The complete family of shifts \old]\label{lem:exact}
Let $u$ be a long occurrence properly contained in the window, of length $Q$ and root length $p$. The starts of all its properly contained periodic shifts are $q+h+iv$, $0\le i<M$. If the last ends at $q+10v-b$, then
\[
 0<h,b\le v,\qquad Q<2v,\qquad Q<v+p,\qquad
 h+b+Q=(11-M)v,\qquad 8\le M\le10 .
\]
\end{lemma}
\idea As for \cite[Lemmas~6.1 and~7.1]{III}, translate the two blocking letters as far as possible. Two laps contain a marked tenth. A current root of length at least the length of this tenth cannot cyclically contain it. For a shorter root the two laps give agreement over a period sum. Thus $Q<2v$. The overlap with the next translate is $<p$, giving $Q<v+p$. Counting the two gaps gives the asserted identity. Write $g_i$ for the occurrence at the $i$-th start, indexed from zero.

\subsection{Certification at the ends}
Use the inward segments transferred from the two fixed factors as in \cite[Lemmas~6.16 and~6.23]{III}. Each segment starts with the extreme turned image on its side if that selected site lies strictly outside the seam, and is empty otherwise. Follow the consecutive sources up to the seam, keeping the terminal image exactly when long. For the count of all sites, the cut at each end is the later, in inward coordinates, of the window boundary and the last start in the segment, or the boundary itself if the segment is empty. For the count of persistent images take $e_A=q$ if the left segment has fewer than two members, and otherwise take the greater of $q$ and its last start. On the right use inverse coordinates with $\bar q=|C|-q-10v$. First omit the terminal member of the inward segment if its input falls below $\theta$ for some subset of the selected sites, then use the same two-member rule with $\bar q$. For prefix data put $e_B=\bar q$. An end is active if its cut reaches the first reference start read inwards, that is, $e_A\ge q+h$ or $e_B\ge\bar q+b$ on the respective sides. Count $g$ in the middle when $e_A<\st(g)$ and $\en(g)<|C|-e_B$. A type consists of equal words with congruent starts modulo $v$.
The transfer test for a kept reading is strict. It gives more than $n-20-42-U=53$ periods down to $335$ and more than $n-20-41-U=\theta$ by Lemma~\ref{lem:i2} at $333$.

\begin{lemma}[End and middle counts \new]\label{lem:ends}
One certification segment covers at most four translates of one occurrence. If it covers four, there is no long occurrence strictly between the starts of the first two in the inward order. Write $\mathcal Z(W,q_0,e)$ when $W\in\SCan_{n-w,r}$ has a spelling $GDR$ with $D$ a side of a rank-$(r-1)$ canonical triangle, $|G|\le q_0$, and a certification or un-certification sequence to the right whose first start is at most $|GD|$ and whose last start is at least $e$. For a family exhausting all strict starts in the window, if $3\le j<M$ and $\mathcal Z(C,q,\st(g_j))$ holds, then
\[
 j=3,\qquad Q>84p,\qquad h<(v-Q)_++41p ,
\]
with $b$ in place of $h$ for the corresponding estimate in $C^{-1}$. Here $x_+=\max(0,x)$.
For a single type the persistent middle bounds, with zero, one and two ends active, are $5,4,3$. For arbitrary types the bounds $7,6,5$ suffice even for the two-fraction middle.
\end{lemma}
\idea For the end count apply Lemmas~\ref{lem:face2} and~\ref{lem:f} in \cite[Lemmas~6.4 and~7.8]{III}. More than four yields an overlap in $m$. Four must occur consecutively with the predecessor at the cut or earlier. For the middle count the ordinary sources away from the seam contribute at most one per inactive end. There is also one possible right source which persists in order but falls below cutoff in another order. We describe the seam count and its interaction with this source, replacing the corresponding parts of \cite[Lemmas~6.19 and~7.2]{III}.

In a middle of one of the selected forms $S\rho S,S\rho SS,SS\rho S$, with $S$ a possibly empty side piece, at most three long occurrences meet the seam. Indeed an intermediate member of period $p$ ending before the fraction ends uses at most one flank overlap, two sides and a proper intersection, in all at most $42p-4$ letters. For a late start count from the other end. For an empty fraction use its cut. Thus two intermediate members would both cover the fraction. The earlier has at most $31p-3$ letters before the later one starts, giving an impossible overlap of at least $22p+3$. In a free middle an intermediate member costs at most $2(11p-1)+10p-1$. With two long fractions, missing both confines an intermediate member to a flank overlap, a side and a proper fraction, or two proper fractions and one side, at most $32p-3$ letters. Each fraction lies in a unique maximal reading, long by the bounds on both fractions. Hence at most four members occur and at most three have one period length. A homogeneous triple among four consists of the two outside members and one interior member.

Suppose the exceptional right source (the first source strictly to the right, persistent in increasing order but short for some subset) coexists with three seam sources of its type. It is kept, since selected sites always persist. Both neighbours turn, since with at most one changing bit the increasing run realizes every setting. The equal-length face changes by at most $11p-1$ and the other by at most $21p-1$. From the failed reading $\le\theta p-1$ the final length is $\le(\theta+32)p-3$. Thus its turned predecessor, with its own bit removed, has length at least $B=(n-\theta-52)p+4$. Use the immediate predecessor of that turned member, which may be the intervening second carrier. If this predecessor stays, this is already the input bound. If it turns, the overlap $o$ with that neighbour is lost before any gain. The input length is bounded below and above as follows at $333$, with $k$ terminal sides.
\[
 o+B-\begin{cases}11p-2&\text{equal lengths},\\21p-2&\text{unequal lengths}\end{cases}
 \ \le\ |\text{input}|\ \le\ o+k(10p-1)+\capC p-1.
\]
At $333$ use $B=228p+4$. Equal lengths with two sides leave a contradiction of nine letters, unequal with one side of eight. In the unturned case use $o\le p-1$ or $11p-1$, respectively. Above $333$ use $J=n-\theta-83-\capC$, equal to $1$ at $335$ and $H-167$ thereafter. Even dropping the last letter of saving from the upper bound, the turned cases retain at least $Jp+8$ and $Jp+7$ letters, respectively. In the two-fraction spelling each fraction has a unique long carrier. They occur in physical order since a reversed carrier would contain the other fraction. If the middle member of the homogeneous triple carries the left fraction, the last cannot contain the right fraction. Stopping before its end costs at most $(p-1)+(10p-1)+(11p-1)=22p-3$. Hence the right carrier intervenes immediately before the last member. It has the other period length, giving the one-side bound. If the middle member carries the right fraction use the equal-length bound, gaining a further $10p$ in the one-side comparison against the unequal case. The reflected spelling reverses the fractions and interchanges the side counts. This proves the two counts.

\begin{lemma}[One shift class, O4 \new]\label{lem:one}
All properly contained long occurrences have congruent starts modulo $v$.
\end{lemma}
\idea If there are $k\ge2$ classes, each has length $<v$ and at least nine members. Call sites with long preimages old. Between the all-site cuts every triple contains an old site, since a missing preimage needs a turned neighbour. A turned site between two non-old ones has no non-old translate in its class. Indeed its return exceeds $\beta$ with both neighbours off, while a missing translate reads less than $\theta+42$. Use the cuts of \cite[Lemma~7.3]{III}. We need the exclusion of five reference starts between them when up to four old members are allowed.

For $k\ge4$ they give five disjoint triples. For $k=3$ gaps $3,3,3$ give four old sites of one length, while gaps $2,3,3$ in any admissible order force a turned site between two missing ones in a class containing a missing site. For $k=2$ five starts span nine alternating positions. With three old sites a gap of two missing sites abuts an old site with a missing neighbour on the other side, forcing the same contradiction. With four, the distributions $(0,4),(4,0)$ violate the length bound. In $(1,3),(3,1)$ use the isolated turned site or an empty triple. In $(2,2)$ place the two old sites among the four intervening positions. Of the six placements, those with no empty triple or isolated turned site require a reading both $>\beta-21$ and $<\theta+21$. Numbering the nine alternating positions from one, the last possible four-site sets are $2367,3467,3478$. Compare positions $3,5$ in the first, $3,1$ in the second and reflect the first for the third.

Hence one end covers three. Each class has an internal representative there. A reading initially at least $\theta+42$ stays long. For a shorter reading the strict test forces the complementary choice and the transfer estimate gives the same reserve. Transport the three-member table round the period. The interior translates now persist. At an active end four members of a class would have an intervening start, so at most three occur there. At an inactive end discard one per class. With two, one or zero active ends the two classes leave at least $6,10,14$ against $5,6,7$.

\subsection{The two central sources}
Write $X=A_1Q_sB_1$, let $l=|A_1|$, $e=|A_1Q_s|$ and put $w_0=\theta+21$. For $3\le j$ and $j+5\le M$ consider the preimages $x_j,x_{j+1}$ of $g_j,g_{j+1}$.

\begin{lemma}[Interior shifts and visible ends, $6.26'$ and $7.5'$ \new]\label{lem:visible}
All interior shifts have long preimages. For $2\le i\le M-3$ the source has length $Q$ if neither it nor its neighbours turn in reverse, and length $>w_0p$ otherwise. For each indicated pair with both source lengths at least $w_0p-2$, and for the inward pair $(x_3,x_4)$ in the exception below,
\[
 \st(x_j)+\theta p\le l \quad\text{or}\quad e+\theta p\le\en(x_{j+1}).
 \tag{V}\label{eq:vis}
\]
\end{lemma}
\idea We give the counts replacing \cite[Lemmas~6.26, 7.4 and~7.5]{III}. A missing copy with one turned neighbour has measure $<\theta+11$ against $>\beta-21$. With two it has measure $<\theta+22$ and an interior turned neighbour has only one active equal-period face, giving $>\beta-11$. The persistent count now forces three translates at one end, since otherwise $4,5,6$ would remain against $3,4,5$.

For the visibility comparison first suppose both lengths are at least $w_0p-2$. Failure of (V) puts at least $21p-1$ letters of each source in the middle. One side leaves at least $11p$, forcing containment of the next fraction. A carried fraction leaves the other source at most $(p-1)+2(10p-1)=21p-3$ letters, unless that source meets the other fraction. The latter has a different period. One side and a non-containing intersection then give at most $21p-2$ letters. In the stronger cases $Q\ge w_0p+1$ and $Q\ge(w_0-1)p+5$ with $p\le7$ use $21p+2$ and $20p+6$ respectively, each at least $21p-1$. A source trapped between the fractions with less than $22p$ letters cannot be long. This deals also with a free middle and the reflected orders. In a homogeneous triple the two outside measures cannot both exceed $\capC+11$ (the three-source estimate). The middle member must carry a fraction, leaving a side and an overlap at one of the outside members.

For the actual source of a reverse actor use the complementary bound $n-20-(H+31)-22=H-73$, since the empty choice costs at most $H+31$. The erased return exceeds $d_B-20$. With a turning neighbour identify the outer junction through $32$ periods of the next translate by Corollary~\ref{cor:marks}. When its outer neighbour turns the two contributions cancel. Otherwise erase the shared face against the copy of length $Q$. One remaining loss costs $<11$, giving $>d_B-31$. With both neighbours turned and both exterior bits zero, $Q\le(w_0+22)p$ would force both outside measures above $n-w_0-42\ge\capC+11$ throughout the range, contrary to the three-source estimate. Otherwise subtraction of $22p$ suffices. With no turning neighbour the source is exactly $Q$. In particular $74p-2-(11p-1)-(10p-1)=53p$ at $333$. This explains the integral cutoff in the next lemma.

\begin{lemma}[The margin and its exceptional case \new]\label{lem:margin}
Every kept reading at an interior member exceeds $n-42-U$ periods and every complementary reading exceeds $H-73$. From $335$ we have $Q>74p$. At $333$ either $Q\ge w_0p-2$ or the data are product data with $M=8$ or $9$, $p\ge8$ and no reverse actor among the translates. In this exception number inwards from an end covering exactly three, the opposite end covering at most three. These three end an un-certification whose last four choices are turns with labels $(2,1,1,2)$. The inward pair $(x_3,x_4)$ satisfies \eqref{eq:vis} and yields a cover of at least four at one end.
\end{lemma}
\idea Read from the segment covering three, including its terminal long image. The two matching junctions give the same interior tables everywhere. Changing both bits costs $<22$, so a weak turned test gives all kept readings $>n-42-U$. Since $Q/p\le H+31$, the opposite readings exceed $n-20-(H+31)-22=H-73$. If the middle choice is kept, its strict test gives every kept reading $>L-22>w_0$. If turned, the weak test gives opposite reading $>n-20-U$. The two signed gains together cost less than $21$, giving $Q/p>n-41-U=w_0$ down to $335$. At $333$ suppose $Q<w_0p-2$. One turning neighbour or a low middle label already gives more than $w_0$. A translate in $\Sigma_C$ gives a reading $>\beta$ and $<Q/p+21$. Here an endpoint uses its adjacent interior reverse actor if turned and otherwise only its exterior face. Thus there is no reverse actor among the translates. In the sequence witness both neighbouring bits are on, with $T(1,1)\le U<T(1,0)$. If the sequence continues past the third translate, the next bit is forced on by $T(1,0)>U$, and a low label at the third translate gives the low-centre estimate. Consecutive highs force a preceding low, giving $Q/p>n-20-L-21-10.5\ge84$ unless the centre has index one, when the head is a reverse actor. Certification ending there would require $T(1,0)\le U$ at the terminal member. Testing the predecessor leaves only an un-certification ending there, with predecessor and three members turned and labels $(2,1,1,2)$. A cover of four at the opposite end gives $Q>84p$, and the prefix count excludes prefix data. Thus the opposite cover is at most three and $M=8$ or $9$.

At $333$ the remaining weak test has $218<T(1,1)\le219$. Write $o=\pos{Q-v}$. Count only the actual intersection of each swallowed side with the occurrence, since the gap when $v>Q$ may absorb some of that side. The two losses $\Theta$ include $2o$. Before subtracting the gains the kept reading is at least $(n-20-U)p+2$ letters and the gains total at most $2(10p-1+\lfloor(p-1)/2\rfloor)\le21p-3$. Hence
\[
 Q\ge(w_0-1)p+5+\Theta,\qquad \Theta\ge2o .
\]
At $333$ this is $73p+5+\Theta$, sufficient for $p\le7$. Failure gives $p\ge8$, $2o\le\Theta\le p-8$. There are no turned translates. The interior copies are literal at spacing $v$ and at least $M-6$ sources meet the seam. Failure of both visibility tests now puts at least $20p+6+\Theta$ letters of each in the seam. We give the details for the extra shapes, writing $S$ for a side piece.

In $S\rho SS$, $SS\rho S$ and $SF_1SF_2S$, the sources have equal periods and so cannot carry fractions of different periods. With neither carrying, a source wholly in the seam costs at most $42p-4$ with two sides at one end, or $32p-3$ between two fractions. In the residual, when $v>Q$, $M=9$ and the next source meets the seam by the opposite cover bound, so the second is wholly inside. Otherwise the sources cover the seam and every fraction would straddle their junction. Two disjoint fractions cannot do this. For one, the end with one side needs $\ge10p+7$ letters in it. A non-containing intersection forces its period $q_1\ge9p+9$ by Lemma~\ref{lem:overlap}, against $11q_1\le22p-2$ for a long fraction covered by the two reads.

If one source carries the sole fraction, or the fraction next to the other source, the latter gets at most $o+20p-2$. In the two-fraction spelling the remaining source is trapped with $<22p$ letters or reads $\ge10p+7$ in the remaining fraction. When this fraction is covered the preceding calculation applies. When $v>Q$ and the second carries $F_2$, the stretch through $x_5$ is copied continuously. Outside turns reach at most $21p-2$ into the end labels, while $v>72p$. The start of $x_5$ is at most $e$, since otherwise the opposite end covers four. Writing $y=\en(x_3)$ and $j'=\st(x_4)$, translate precisely $F_1\cap[y,j')$ by $v$. This interval in the last side has length at least $13q_1-22p+2>10q_1$, impossible. Here both fractions have more than thirteen periods.

For a right cover the inward pair is $(x_{M-5},x_{M-4})$ in original order. Test $DF\rho$ in that order, even for an empty fraction. A second source covering $\rho$ leaves at most $20p-2+o$ for the first. Starting inside $\rho$ and reaching its end needs at least $20p+6$ letters there against $11p-1$. Ending earlier without carrying costs at most $31p-3$. For the other shapes reverse both the order of the fractions and the side counts. At eight $Q\ge v$. At nine with $v>Q$, $\en(x_{M-6})\ge l$ by the opposite cover bound. The interval from $\st(x_{M-6})$ through $\en(x_{M-4})$ is $v$-periodic by the same retained stretch. Thus translation by $-v$ stays within the required cuts.

For the ordinary short remainder with one side at each end, three sources force the middle one to carry the remainder and leave at most $o$ in it for another. Thus $M=8$ and both intersections $\mu_3,\mu_4$ with $\rho$ are at least $10p+7+\Theta$. For the seam root $c$, periodic overlap and non-containment give
\[
 9p+9+\Theta\le |c|\le10p-1 .
\]
Indeed a period of length at least $10p$ would cyclically contain the current tenth.

The first intersection is a prefix of $\rho$. The second starts at $\sigma'=\mu_3-o\ge |c|+8+o$. Copy the prefix one period $|c|$ to the right, stopping at $\min(|\rho|,|c|+\mu_3)$. It meets the second occurrence in at least $\min(|c|+\mu_3-\sigma',\mu_4)\ge p$ letters and extends it to the left. This contradicts maximality. Thus (V) holds directly. The comparison from this pair below gives at least four, contradicting $Q\le w_0p-3$. This is the only use of direct visibility in the margin argument.

\begin{lemma}[Reaching a central source \new]\label{lem:pair}
For each pair satisfying \eqref{eq:vis} in Lemma~\ref{lem:visible}, either $\mathcal Z(C,q,\st(g_j))$ or $\mathcal Z(C^{-1},\bar q,\st(g_{j+1}^{-1}))$ holds.
\end{lemma}
\idea Work from the visible end. On the visible end the extreme selected site precedes the tester with an intervening long member. Use the actual word $X$ of depth $d_B$ and its common prefix with the fixed operand. The common $\theta p$ letters identify the start and phase of the tester on the canonical factor. For a kept tester use the block $[21p,32p)$ from its left end in the one-sided comparison and the two tenths $[32p,52p)$, which end before $\theta p$. For a turned tester use the original complement, of at least $d_B$ periods, where $62<d_B-10$. The left loss is at most $21p-2$. If no sequence reaches the tester, all earlier supported readings, the terminal toggle of the tester, and the aligned marks transfer to the fixed factor. For both tester settings the prefix comparison includes the last member whenever its image is long. The first selected site would turn there. Transport the reaching sequence to the output as in \cite[Lemmas~7.6 and~7.7]{III}. For the exceptional pair this argument uses (V), survival of more than eleven periods and persistence, independently of the margin estimate.

\begin{proof}[Proof of Theorem B]
If a long occurrence exists, take its complete family. Lemmas~\ref{lem:exact} and~\ref{lem:one} leave three possibilities.
\begin{enumerate}
\item[$M=8$.] Use $(3,4)$ in Lemma~\ref{lem:pair}. Either end must cover four. Here $Q\ge v$, and $h,b\ge2v-Q>Q-2p>82p$, whereas the covered end has margin $<41p$.
\item[$M=9$.] Use $(3,4)$ and $(4,5)$. The four-shift bound excludes five in either orientation. The first pair forces four on the left, the second four on the right. The two sequences may be chosen separately since both inequalities concern the same $h,b,Q,p$. Adding the margins gives $2v-Q<2(v-Q)_++82p$. For $Q<v$ this implies $Q<82p$, contrary to $Q>84p$ (Lemma~\ref{lem:ends}). For $Q\ge v$ the left side exceeds $Q-2p>82p$.
\item[$M=10$.] The pair $(4,5)$ requires five members at one end.
\end{enumerate}
This proves the assertion. The counts for one and two fractions and the exceptional comparison are given in Paper~IV, Lemmas~{6.20}, {6.21}, {6.29}, {7.2}, {7.3}, {7.7}, {7.9} and~{7.10} and Theorem~{7.14}.
\end{proof}

\section{The cut of a window and the price lemma}\label{sec:price}
Assume the hypotheses of Theorem~C. Throughout this section and the next $V_0=wG$ is a marked cyclic shift as in Definition~\ref{def:marked}. The window contains no long occurrence properly. Either $w$ has at least eleven full periods or $V$ is cyclically eleven-free of rank $r$. A \emph{rigid cyclic shift} is a cyclic shift of $V$ which contains a tenth power of rank $r$ and is not a fractional power of any root of rank $r$. A \emph{tight} period is cyclically eleven-free of rank $r$. In the tight case $w=a^{10}a_0$.
Use the word $X$ selected for C. A copied interval is a maximal literal interval between successive outputs of turns ordered from left to right, including the initial and final intervals. The two adjacent turns, when present, are its bounding turns. The portion selected from this copy may be trimmed at exterior ends only. With no turns the maximal copy is $X=C$ and the portion is $X[|L_0|,|L_0M|)$ for $X=L_0MR_0$.

\begin{lemma}[The copied interval \new]\label{lem:copied}
Write $X=L_0MR_0$ and $N=10$. Use the actual ends of the selected $X$, and take the turns in increasing order. There are positions $s_0,s_3,J_0,J_1,p_1,p_2$ and words $S_0,S_1$ with the following properties.
\begin{enumerate}
\item[(B6.1)] $J_0\le J_1\le N-1$, $N-1\le J_1-J_0+3$, and $s_0\le z_j$, $z_j+|w|\le s_3$ for $J_0\le j<J_1$.
\item[(B6.2)] $q+N|V|\le s_3+2|V|$, and if $s_3\le q+N|V|$, then $C[s_3,q+N|V|)$ is a fractional power of rank $r$.
\item[(B6.3)] $s_0\le q+2|V|$, and if $q<s_0$, then $C[q,s_0)$ is a fractional power of rank $r$.
\item[(B6.4)] $0\le s_0\le s_3\le |C|$, $0\le p_1\le p_2\le |X|$, and $C[s_0,s_3)=S_0\,X[p_1,p_2)\,S_1$, with $S_0$, $S_1$ empty or subwords of sides.
\item[(B6.5)] If $p_1<p_2$ and $p_1<|L_0|$, then $X=P u E_2 X[p_1,|X|)$ for a turned long occurrence $u$ and facing side $E_2$.
\item[(B6.6)] If $p_1<p_2$ and $p_2>|L_0M|$, there is a turned long occurrence $u$ with $X=PuS$. If $p_1<|P|$, then $p_2\le|P|$ and $X[p_2,|P|)$ is empty or a side subword. In all cases either $p_2\le|P|$ or $|P|\le p_2\le|P|+|u|$ and $X[|P|,p_2)$ is a current fractional power.
\end{enumerate}
\end{lemma}
\idea Following \cite[Lemmas~5.11--5.13]{III}, we retain the part of each turned block between two successive cuts. The total allowance is $21+20+21$ periods, so $d_C=\theta+62$ suffices, with strict loss. Lemma~\ref{lem:alpha} supplies the exceptional block. The protected interval starts ten periods beyond the overlap, more than the side piece. A retained remainder meeting the window extends to a long maximal occurrence, hence reaches an end on prolongation. Its intrusion there is shorter than $v+10|a|\le2v$, where $v=|V|$ and $a$ is the marked root. Take the gap before the first retained remainder starting beyond $q+v+10|a|$, or the terminal gap if none exists. The preceding remainder can intrude only from the left and the following one only from the right. The two exterior fractions leave at least six designated marks between them. Keeping the actual right label gives (B6.6).

\begin{proposition}[The layout in the form of ART, Lemma 7.18 \old]\label{prop:space}
Under the preceding hypotheses there are $s_0,s_1,s_2,s_3$, $0\le J_0\le J_1\le9$ and nonnegative integers $\ell_1,\ell_2,\ell_3$ such that $J_1-J_0\ge6$, $\ell_1+\ell_2+\ell_3\le3$, and the marks with $J_0\le i<J_1$ are in $C[s_0,s_3)$. The three successive pieces $C[s_0,s_1)$, $C[s_1,s_2)$, $C[s_2,s_3)$ contain no $V_0^{\ell_1} w$, $V_0^{\ell_2} w$, $V_0^{\ell_3} w$, respectively. The $s_i$ are nonnegative positions. An interval with reversed endpoints is empty.
\end{proposition}
\idea
This statement is equivalent to exclusion of such a window. An interval avoiding $V_0^{\ell_1} w$ houses at most $\ell_1$ consecutive marked occurrences. Each of the two cuts can split at most one more. Thus the three pieces would give $6\le J_1-J_0\le \ell_1+\ell_2+\ell_3+2\le5$. Conversely exclusion implies the layout. This is the three-piece argument of \cite[Lemma~2.1]{III}.
\begin{lemma}[The reduction to two tight windows \old]\label{lem:five}
Under the hypotheses of Proposition~\ref{prop:space}, the layout holds if and only if five cases are excluded. First take unprepared prefix data. For the remaining cases take product data with no prefix witness and use the selected cuts. Exclude the rank-two case, the higher-rank case with a rigid cyclic shift, and the two higher-rank cases in which $V$ is tight and has no rigid cyclic shift, according as the product is unprepared or prepared. The preparation depth is $d_C$.
\end{lemma}
\idea
Take the prefix alternative first if available. It already satisfies the semicanonical bound, so there is no preparation. Otherwise use the copied interval on the product and test its rank. In higher rank, eleven whole periods on a marked rotation give a rigid cyclic shift by cutting eleven periods before the first disagreement of the two periodic words. Thus a remaining window is tight and its marked exponent is exactly ten. Whether $Z\in\SCan_{\kappa_0^C,r}$ determines its flag \cite[Proposition~8.11]{III}.
\begin{lemma}[The first three exclusions \new]\label{lem:easy}
The prefix, rank-two product and higher-rank rigid cases of Lemma~\ref{lem:five} do not occur.
\end{lemma}
\idea
For a prefix there is a single canonical factor to compare with the copied text. In the thick case four whole rigid cyclic shifts in the common prefix isolate the bounding turn. In the tight case one compares three housed marks in the common prefix with a fourth in the copied text. A rank-$r$ fraction in the stream then costs fewer than twelve periods of its own root. A complete inherited arm is an \emph{anchor}. At a \emph{clip} the window endpoint lies strictly inside the arm. The endpoint comparison covers the anchored placement in which the prefix falls short of three marks. At a clip at least five marks are housed. If there are just five, the right fraction houses mark $8$. A long occurrence meeting the tenths in marks $1$ or $2$ cannot escape past marks $3,4$. A start within the visible stream is excluded by shortness, and an earlier start would give a left fraction through mark $0$, excluded by the two-end bound with mark $8$ on the right. Both tenths are therefore clear in both words. With six housed marks the six-mark comparison applies directly. In either case the bounding decision would turn an occurrence in the fixed factor, or the surviving common prefix would extend beyond the cut defining the middle \cite[Lemma~8.16]{III}.
At rank two the old sides are powers of letters. Put the visible remnants, sides and inherited pieces in order. Counting changes of signed letter on the ten complete periods forces exactly five periodic pieces in the selected partition. It has at most fourteen pieces, at most five tagged periodic, and all other pieces unary. Each periodic piece has length strictly greater than $v$ and strictly less than eleven of its own periods. Indeed let $\gamma\ge19$ count changes in a cyclic lap. Four periodic pieces give at most $8\gamma+14$ changes and five with a short piece at most $9\gamma+14$, both below $10\gamma$. On any carrier of period $d$ with cyclic count $a\ge2$, a piece of length $\ge11d$ would give $v>10d$ by periodic overlap. Thus $10a\le\gamma+1$ from the first lap. The piece costs at most $\gamma+a+2$ changes and the other pieces at most $8\gamma+13$, giving $\gamma-a\le15$, against $\gamma-a\ge9a-1\ge17$. This applies also after reassigning a piece to a new carrier. Both arms therefore meet the middle.

For $X=LdfeR$ put $\ell=|L|$ and let $[\alpha,\beta)$ be the visible copy. With the chosen fixed operand $A$ beginning in $L$, take the terminal left tile $X[j,\ell)$, $j=\max(\alpha,i)$, of Paper~IV, Proposition~{9.13}. The prefix uses at most one periodic tile in three pieces and the suffix at most three in seven. Either $i=\ell$ or a long occurrence in $X$ or $A$ starts at $i$ after the guard start and reaches $\ell$. Tagging an empty tile as periodic contradicts the lower bound above (Paper~IV, Lemma~{9.14}). On the occurrence's own period $d_c$, guard overlap and unary side give $j-i<12d_c$. Indeed a start before a strict clip would leave at most four periodic tiles. In $A$ the original blocker limits the part after $\ell$ to $<12d_c$, giving $<12+11+12=35$ periods in all. In the copied word a piece reaching the opposite raw edge contains the central tile and the inward tile of the opposite arm. Each is longer than $v$, contradicting the bound $<2v$ for a current fraction in the stream. If the occurrence ends inside the copy, extend the terminal tile to that end, deleting covered suffix pieces and restricting the first surviving one on its carrier. Neither count increases, so on this same line the extended tile costs $<11$ periods, again impossible \cite[Theorem~9.15]{III}.
\subsection{Agreements on a rigid rotation}
A fraction on the periodic word agreeing for $B$ letters with a current root of length $d$ has $B<v+d$ by period comparison. The following refinement of \cite[Lemma~11.7]{III} saves one period.
\begin{lemma}[L31 and OV \new]\label{lem:l31}
In the higher-rank rigid case, given the product cuts and no properly contained long occurrence at cutoff $\theta$, every current fraction on the bi-infinite $V$-word has length $<31d$ on its own period $d$.
\end{lemma}
\idea Suppose a maximal agreement has $B\ge31d$, with translates $[a_j,e_j)$, $a_j=a_0+jv$ and $q<a_0\le q+v$. The eleven periods with their preceding blocker, and the last eleven with their following blocker, lie on no current line. Use the nine successive positions for exterior fraction, side, arm, three middle pieces, arm, side and exterior fraction, allowing empty pieces. Denote the right cuts by $x_i$.

If $v\ge31d$, no arm contains $[a_j-1,a_{j+1}+11d)$ or $[e_{j-1}-11d,e_j+1)$. Indeed the first contains the two blocked prefixes on opposite ends of the twenty periods $[a_j+11d,a_j+31d)$, the second the reflected pair. Apply the two-tenth comparison of \cite[Lemma~11.5]{III}. Moving past each side costs less than ten periods, and a periodic piece cannot cross a blocked eleven. Write $K'$ for the last index with $e_{K'}<q+10v$. Since $B<v+d$, we have $K'\ge7$. The arm restrictions give $x_4\le e_2$ from the left and $x_4\ge a_{K'-3}>e_2$ from the right, including $B=v$.

Otherwise $B>v$, and $o=B-v<d$ with $v>30d$. Let $K'$ be the last index with $e_{K'}<q+10v$. An arm cannot contain $[e_j-11d,a_{j+2}+11d)$ since $B+20d\le2v$. At the left use the preceding blocked suffix if $q\le e_{-1}-11d$ and at the right the next blocked prefix if $q+10v\ge a_{K'+1}+11d$. Call such ends early. The left restrictions give $x_4\le e_2$ when early and $x_4\le e_3$ otherwise. From the right $x_4\ge a_{K'-3}$ when early and $x_4\ge a_{K'-4}$ otherwise. Two early ends give $K'\ge7$, one gives $K'\ge8$. In both cases $B<2v$ gives a contradiction. Two late ends give $(9-K')v<22d-o<v$, requiring $K'\ge9$ while $B>v$ gives $K'\le8$.

We finish the rigid case. In the four comparisons with a bounding turn, a reading uses an overlap, a side and a stream interval. Its length is at most $11d-1+10d-1+31d-1=52d-3$ throughout the range, strictly below $\theta d$. Of the nine designated rigid cells each lies in an arm or strictly straddles a boundary, since none lies on a side or on one current line. For the copy $C[s,s')$ and window $[q,q')$ put $e_L=[s<q]$, $e_R=[q'<s']$. Write $X=L_0MR_0$. For a seam turn on $PuS$ set $g_L=1$ if $P=L_0D$ with $D$ empty or part of a side, and zero otherwise. Reflect at $S$ for $g_R$. Both gains vanish without preparation. The two exteriors have at most $2-2e_i$ pieces each and the middle at most $1+g_L+g_R$, so the available boundaries number $b\le6+g_L+g_R-2e_L-2e_R$.

Each arm has capacity $1+2e_i$. Suppose both arm words are nonempty and an occupied end has gain one with a later rigid cell in the seam or opposite arm, reading inwards. A long site beginning in that arm in $X$ would have to escape across the later cell. In the operand it costs $<31$ periods in the arm, $<10$ in the side and $<11$ beyond by the original blocker. Thus three cells at a clip are impossible since they force such a start in one word. At a complete end the first housed tenth transfers the bounding turn, since a reader from before the arm must either satisfy the $52d-3$ bound or cross the cell. Hence the capacity drops to $2e_i$ (Paper~IV, Lemma~{11.13}).

With neither arm occupied $b\le8$. With both occupied use the opposite witnesses to obtain $9\le b+\sum_{i=L,R}(1+2e_i-g_i)\le8$. If only the left houses cells, say $l$, then
\[
 9\le b+l\le7+g_L+g_R-2e_R\le9 .
\]
Equality forces both gains, $e_R=0$, $l=1+2e_L$, three middle pieces and every boundary strictly inside a different cell. An empty right arm would lose a boundary by coincidence or at the endpoint. The four cuts bounding and separating the middle pieces split four distinct cells, so $M$ contains a whole cell. This supplies the witness giving $l\le2e_L$, a contradiction. Reflect for the right. See \cite[Lemmas~11.4 and~11.7, Theorem~11.13]{III} and Paper~IV, Proposition~{8.15}, Theorem~{9.15}, Lemma~{11.8} and Theorem~{11.14}.

\subsection{The price at an inherited cut}
For the rest of the argument $V$ is tight without a rigid cyclic shift. The marked word is $w=a^{10}a_0$. A fraction in the stream is shorter than twelve periods of its own root. On an inward-oriented fixed operand $A$ with inherited prefix $L'$, a reader is a current fraction $A[\beta,\beta')$ of period $d$, with $\beta<|L'|$, $\beta'-\beta\ge\theta d$ and $A[\beta,|L'|)$ twelve-free of rank $r$. For a clip at $p_1$ apply the test to the portion starting at $\max(\beta,p_1)$. In either test the absence of a reader bounds that portion strictly below $\theta d$. We call an upper bound on the length through the indicated pieces its price.

\begin{lemma}[Price lemma \new]\label{lem:price}
In the inherited-cut comparisons for a prepared product the following estimates hold.
\begin{enumerate}
\item A reading through a stream portion, a side and an overlap with a distinct blocked seam line has length $<33d$ for period $d$. With two sides it is $<43d$.
\item In the proper forward Type~4 spelling the price through the twelve-free stream, two sides and the inverse and blocked forward pieces is $<52d$. Use the actual loss $E_1K_1D_1$, the two literal products, a twelve-free start and the original blocked ends longer than eleven periods. These hold with two arms and on the surviving arm of the forward rows since each end exceeds $(H-91)\sigma$ for seam period $\sigma$.
\item In the inverse-gap comparison on the receiving arm suppose the donor line of period $p\ne\rho=|a|$ contains $GwG$, $G\ne1$, $|G|+|a_0|<p<10\rho$. A forward $a$-reading cannot read $\rho$ letters of $G^{-1}$. With the two inverse-mark ends, the non-arm allowance $<31\rho$ and the receiver overlap $<11\rho$, its price is $<45\rho$.
\end{enumerate}
\end{lemma}
\idea The first sum is $12+10+11$, and a second side adds ten. For the last assertion translate the second $G$ back by $p$ into $w$. A full period in the inverse gap would identify a cyclic shift of $a$ with one of $a^{-1}$. The resulting reflection fixes a letter or interchanges adjacent letters with their inverses. Both are impossible. Add three pieces of less than $\rho$ to the other two allowances. This estimate is used also in the empty Type~4 comparison.

For the second assertion write the seam root as $b$, $|b|=\sigma$, and denote the overlaps with the inverse piece $K_1$ and the forward input by $a_-,a_+$. The stream and two sides cost at most $32d-3$. For a forward rotation of $b$ the overlaps cost at most $12d-2$. For neither orientation, if one overlap is at least $10d$ then $\sigma<10d$ by non-containment and $\sigma>9d$ by periodic overlap. On the seam circle the first read covers at least $\min(\sigma,9d+1)$ starting positions of $d$-letter words. A reverse read of $2d-1$ letters gives $d$ starts, more than the uncovered set. A common start identifies a rotation with its inverse. Thus the other overlap has at most $2d-2$ letters. If neither reaches ten, their sum is at most $20d-2$. This proves the half-arc estimate.

For an inverse rotation of $b$, $a_-<20\sigma$ and $a_+<\sigma$. If $a_+=0$ the total is at most $52\sigma-4$. If $a_-<\sigma$ the two overlaps cost at most $2\sigma-2$. The remaining case is excluded by the following continuation argument.

\begin{lemma}[Run continuation R \new]\label{lem:run}
In the proper forward Type~4 spelling $e'=E_1K_1$ with $|K_1|\ge\sigma$, no fraction on a rotation of $b^{-1}$ contains the final $\sigma$ letters of $K_1$ followed by $D_1u[0]$ at the indicated seam positions, where $u$ begins in the phase $b$ and $D_1$ is the first input side.
\end{lemma}
\idea In the spelling of \cite[Lemma~3.6]{III} the run continues as $K_1D_3v_0$ with $D_2v_0$ a whole inverse power of $b$ and $|v_0|>(n-10)\sigma$. The last lap of $K_1$ fixes the phase, so the two continuations agree as far as both are defined. If $D_1=D_3\delta$ with $\delta\ne1$, then $\delta$ begins $v_0$ and $D_2\delta$ is a nonempty trivial subword of the old canonical inverse power, against IH~9. Otherwise $D_3=D_1\delta$ and $\delta\equiv D_2$ in $G_{r-1}$. Reading backwards from $v_0$ gives suffix containment. The difference is a trivial subword of an old canonical word and is empty. Thus $\delta=D_2$ and $u[0]=b[\sigma-1]^{-1}$, contrary to cyclic reduction. The three prices and their placements are detailed in Paper~IV, Proposition~{14.12} and Lemma~{15.5}.

\begin{lemma}[Four readings, $F8'$ \new]\label{lem:f8}
Let $x=P_LMP_R$ be maximal of period $d$, length $qd+\rho$, $0\le\rho<d$, where each end piece consists of the overlap with the adjacent occurrence and a side subword. Then $|P_L|+|P_R|\le41d+\rho-1$. If $|M|<md$ with $m$ integral then $|x|<(m+41)d$. For the kept successor at a common bounding turn assume that for either guard choice with the far neighbour off, the guard overlap and a piece of its facing side are followed by a common retained suffix of length $<\theta d$. Use the actual maximal readings. All four kept lengths are $<(\theta+41)d$ and the corresponding complements exceed $Ud$.
\end{lemma}
\idea Add the side costs to Lemma~\ref{lem:core} and cancel $\rho$ before rounding. For either choice of the guard the near piece lies in the guard or its inverse and a side. For either choice of the far neighbour cut at the start of the far hat, leaving only a side piece before its overlap. The retained suffix supplies the middle bound for each guard choice. At $333$ the integral calculation gives $<94d$. From $335$ even the separate estimate $<(53+21+21)d=95d$ suffices. Use this both in \cite[Lemma~13.13]{III} and in the complete-arm comparison of \cite[Lemma~16.1]{III}. The domain, directed comparison, failure of the opposite choice and the direct two-side test all use $U+20+\theta+41\le n$, with equality at $333$. The complementary choice cannot be certified at index one. See Paper~IV, Lemmas~{13.13} and~{13.14}.

\section{Tight products and the fixed operands}\label{sec:rows}
\begin{definition}[The marks and pieces \old]\label{def:budget}
Write $J=[q,q+10v)$, $v=|V|$, $h\in\{0,\ldots,v-1\}$ for the rotation offset of $V_0=wG$ in $V$ (thus $h=(\st_C(w)-q)\bmod v$ for any designated occurrence of $w$), $\rho=|a|$, $\eta=|a_0|$, and $\mu=10\rho+\eta$. Keep the grid
\[
 M_i=[q+h+iv,q+h+iv+\mu),\quad 0\le i\le9,\qquad M_i\subseteq J .
\]
There are $9+\delta$ whole marks, where $\delta=1$ if $h\le |G|$ and $\delta=0$ otherwise. Inside $J$ read, in order, the left periodic flank, the facing old side, the copy of the input between its two bounding edits, the other facing side, and the right periodic flank. The portions of the copy inherited from the fixed operands are called the \emph{arms}. The pieces between the arms come from the last seam turn, or from the old product side if the product is unprepared. Discard pieces of zero visible length.
\end{definition}

\begin{lemma}[Realization on a single product \old]\label{lem:real}
For either preparation flag a tight window without a rigid cyclic shift gives selected operands, a seam-turned word $X$, its facing edits and a partition as above. The intervening copy contains four consecutive whole marks from $M_0,\ldots,M_8$. In ordinary Type~2 below a full relator and in proper Type~3 with positive remnant it retains the first triangle of the last turn and its canonical first product. At a right bounding edit it retains the original label at the final cut. In empty Type~4 it retains the loss of the right context at the counted cut.
\end{lemma}
\idea
Choose the witnesses of the product triangle on the given window, carrying the last seam turn through the computation of $C$ before projecting to its visible pieces. Put $c=s_0+|S_0|$, $b=c+p_2-p_1$ in Lemma~\ref{lem:copied}. The word between $c$ and $b$ is literally $X[p_1,p_2)$. Lemma~\ref{lem:copied} leaves six consecutive designated marks between the two facing old sides. Each side is tenth-free and can meet only the outer end of this six-mark block. The four inner marks are therefore wholly in the raw copy, as in \cite[Lemma~8.4]{III}. Thus $p_1<p_2$ and the entire interval cannot be a current fraction. The alternative in which the next original occurrence begins before the left cut and carries the copy on its line is excluded. The next label and its actual facing side can therefore be located at the right cut even when the opposite end is clipped.

In ordinary Type~2 below a full relator fold the spelling exactly when both original arms are visible. Strip the two triangles prefix first. If $D_3=d_Ld_Md_Q$ relative to $D_1,D_2$ and $E_3=e_Le_Me_Q$ relative to $E_1,E_2$, the middle and its arms read
\[
 (L_0d_L)\ \big|\ d_M\ \big|\ (d_Qv'e_L)\ \big|\ e_M\ \big|\ (e_QR_0).
\]
The common prefix $d_L$ and suffix $e_Q$ belong to the selected operands. The middle fraction extends on the same bare complement. With at most one original arm one may use the original spelling. A forward spelling has the order side, side, remnant. Keep the reduced join of the second cancellation and, in the short empty case, the equality $S=E_2R_t$ when that is the branch of the chosen triangle. Send each input boundary $x$ to $c+\max(0,\min(x,p_2)-p_1)$ and intersect with $J$. The construction can select its witnesses anew on the given window. Its counts and comparisons use these witnesses together \cite[Proposition~14.5]{III}.
\begin{definition}[The row and its terminal charges \old]\label{def:row}
Record the preparation flag together with $(f,e,k,s,j,\Omega)$. The first five entries count positive exterior periodic flanks, strict clips inside outer arms, positive arms, positive middle sides and positive middle fractions. Thus $f+e\le2$, $e\le k\le2$, $s\le2$, $j\le1$. An anchor is called empty when it houses no whole mark. In the unprepared rows such an anchor is a positive arm with its own bounding edit. Read both arms from the exterior towards the seam, inverting the word on the right.

Let $h_i$ count the whole marks housed in arm $i$. For a clipped arm with oriented preimage $[l_*,r_*)$, take its intersections with the long occurrences $[x,y)$ of $X$ or of the selected fixed operand. The outer trim is a longest intersection with $x\le l_*<y$, and the inner trim a longest intersection with $x<r_*\le y$. For each nonempty trim retain the word and position of a maximizing occurrence. A trim is empty if none qualifies. Let $o_i$ count the marks housed by the outer trim. Elsewhere put $o_i=0$. The \emph{normalized count} of arm $i$ is $h_i-o_i$. Set
\[
 \Omega=\sum_i(h_i-o_i),\qquad
 t_*=\sum_i o_i+\#\{\text{whole marks housed in the exterior flanks}\}.
\]
Write $j_h$ for the number of marks housed in the middle fractions and $D$ for the number of distinct split labels, assigning each to its first strictly interior boundary.
\end{definition}

\begin{lemma}[The exact budget \old]\label{lem:tally}
On this grid
\begin{align}
 9+\delta&=\Omega+t_*+j_h+D, \label{eq:identity}\\
 t_*&\le\min(1,f+e)+\delta,\qquad j_h\le j, \label{eq:term}\\
 D&\le B:= f+1-e+k+s+j . \label{eq:split}
\end{align}
Consequently
\begin{equation}
 8+e\le \Omega+f+k+s+2j+\min(1,f+e). \label{eq:demand}
\end{equation}
\end{lemma}
\idea
A current fraction in the tight stream is shorter than twelve of its own periods. Either eleven periods fit in a rotation, or its root length $\sigma$ satisfies $11\sigma>v$ and its length is $<v+\sigma<12\sigma$. If it houses $w$ then $\sigma<10\rho$ and its length is $<v+\sigma<v+\mu$. It houses at most one mark. An old side houses none. Each terminal mark housed in an arm was debited in forming $\Omega$. Every whole mark is now either housed once or split. There are at most $2-e$ exterior sides, hence at most $B$ internal boundaries.

A terminal charge comes with a current fraction from the window endpoint through the mark. At a clip this is the actual occurrence used for $o_i$. Each end pays for at most one. With nine marks, simultaneous charges would extend the two end fractions through $M_0$ and $M_8$, contrary to the two-end bound for the marked stream, including $G=1$ (\cite[Lemma~13.15]{III}). With ten marks both can contribute. Subtracting the left side of \eqref{eq:demand} from its right side gives
\[
 (B-D)+(j-j_h)+\big(\min(1,f+e)+\delta-t_*\big).
\]
At equality every nominal cut therefore splits a different mark and every available middle housing is occupied \cite[Proposition~14.6]{III}.

\begin{lemma}[The arm bounds \new]\label{lem:caps}
At an unclipped arm $h_i\le2$. At a clipped arm $h_i-o_i\le4$, and $h_i-o_i\le2$ if no long occurrence enters from its inner end. The joint bounds are as follows.
\begin{enumerate}
\item[\rm U.] Unprepared, $s\le1$, $j=0$, $\Omega\le2+2e$.
\item[\rm F.] Prepared with $k\le1$, $\Omega\le2k+2e$. If $s=2,j=1$, or if $f+e=2$ and $s,j>0$, then $\Omega\le2e$.
\item[\rm P.] Prepared with two positive arms and a spelling other than empty Type~4, $\Omega\le2e$.
\item[\rm E.] Prepared with two positive arms in empty Type~4, $s\le1$, $j=0$, $\Omega\le2+2e$.
\end{enumerate}
\end{lemma}
\idea
The bounding occurrence is turned in $X$ and the selected operand is fixed. Two disjoint untouched tenths in the common arm separate this decision from changes beyond them. A long occurrence wholly in the intervening stream would cost fewer than twelve periods. The decision would transfer to the fixed word. At an anchored arm three housed marks together with a fourth raw mark give this comparison. At a clip use the positioned outer and inner trims of Definition~\ref{def:row}. Of the marks housed in this arm, the outer trim meets at most $1+o_i$, the inner trim meets at most two, and at most one meets neither trim. At normalized capacity four the inner occurrence meets the penultimate mark and houses the last one. At capacity two without an inward entrant the innermost mark is untouched.

In an unprepared product a reader spends less than $12+10$ periods before the common cancellation word. It must read more than $\theta-22$ periods there. At period $d$ the read there is at least $(\theta-22)d+2$ letters by the two strict costs. On opposite operands these two readings with distinct predecessors would agree for at least $(\theta-22)\min(d_1,d_2)+2$ letters, where $d_i$ are their periods. Eleven periods of the shorter root identify the positioned lines. Both predecessors would be the same letter, and an absent predecessor cannot support such a read. In the long cancellation of empty Type~4 write $K=K_1D_3$. The reads from its common start, on $K_1$ at the left and $K$ at the right, have lengths $l\ge10d_L+4$ and $m\ge20d_R+3$ by subtracting the strict costs $12+10+10+11$ and $12+10+11$. A stop inside $K_1$ leaves $l\ge31d_L+2$. If $l<|K_1|$, agreement through eleven periods of the shorter root forces equal predecessors. Thus $l=|K_1|$, and the right reading continues beyond it to length $m$ by the same test. Now $m-l<10d_R$ by ten-freeness of $D_3$, so $l>10d_R$, contradicting $l<d_L+d_R$ since $l>10d_L$. In the other prepared products Lemmas~\ref{lem:price} and~\ref{lem:f8} exclude the inward reader or transfer the guarding decision. The two-arm reserve is $H-103\ge63.5$ periods. In the improved one-arm cases $H-124\ge42.5$ suffices since the blocked line needs just eleven periods. This gives the bounds of \cite[Propositions~14.12 and~14.13]{III}.

\begin{lemma}[Hidden line \new]\label{lem:hidden}
For a prepared Type~2 last seam turn below one full relator of period $\sigma$ with $|u|>(n-d_C)\sigma$, the prolongation $\widehat v$ of its remainder in $X$ is never selected.
\end{lemma}
\idea For deficit $<33$ the prolongation has fewer than $53$ periods. Otherwise turning it alone restores exactly $u$ as a maximal occurrence by \cite[Lemma~10.10]{III}. The kept and opposite readings are respectively $<d_C+20+42$ and $>n-d_C-42$ down to $335$. Below this use Lemma~\ref{lem:i2} at $d_C+20$ and $n-d_C-41$ to replace both $42$'s by $41$. The need becomes $2d_C+102\le333\le n$. Thus a hidden portion encounters a distinct guard, as required in \cite[Lemma~14.10]{III}. The hidden-line comparison is given in Paper~IV, Lemma~{8.4}.

\subsection{The count}
\begin{proposition}[The flagged rows \old]\label{prop:ledger}
The unprepared possibilities are $(2-e,e,2,1,0,2+2e)$ for $e=0,1,2$. The prepared possibilities are the twenty-one entries of Table~\ref{tab:prepared}.
\end{proposition}
\idea
Insert the U cap into \eqref{eq:demand}. Equality forces $f+e=2$, $k=2$, $s=1$ and $\Omega=2+2e$. For F, P and E use the respective caps and enumerate $0\le f,e,k,s\le2$, $0\le j\le1$, $0\le\Omega\le6$ subject to \eqref{eq:demand}. There are eight F tuples, ten P tuples and three E tuples. The three E tuples also occur in U. Their middle sides and the cancellation used to compare their arms come from different triangles \cite[Proposition~14.14]{III}.
The three unprepared tuples give five sites. For $e=0$ distinguish ten and nine marks, for $e=1$ a marked and an empty anchor, and for $e=2$ the two clips. The prepared list below records the corresponding comparisons in Paper~III. Each comparison uses the revised prices and depths.
\begin{table}[ht]
\centering\small
\begin{tabular}{@{}ll>{\raggedright\arraybackslash}p{.40\linewidth}@{}}
\toprule flag, family & $(f,e,k,s,j,\Omega)$ & comparison in Paper III\\ \midrule
prepared F & $(0,1,1,1,1,4)$ & \cite[Lemma~16.1]{III}\\
prepared F & $(1,0,1,1,1,2)$ & \cite[Lemma~16.1]{III}\\
prepared F & $(1,1,1,0,1,4)$ & \cite[Lemma~16.1]{III}\\
prepared F & $(1,1,1,2,0,4)$ & \cite[Lemma~16.1]{III}\\
prepared F & $(2,0,1,0,1,2)$ & \cite[Lemma~16.1]{III}\\
prepared F & $(2,0,1,2,0,2)$ & \cite[Lemma~16.1]{III}\\
\addlinespace
prepared P & $(0,1,2,2,1,2)$ & \cite[Lemma~16.2]{III}\\
prepared P & $(1,0,2,2,1,0)$ & \cite[Lemma~16.2]{III}\\
\addlinespace
prepared F & $(2,0,1,2,1,0)$ & \cite[Lemma~17.3]{III}\\
prepared F & $(1,1,1,2,1,2)$ & \cite[Lemma~17.3]{III}\\
prepared P & $(2,0,2,1,1,0)$ & \cite[Lemma~17.3]{III}\\
prepared P & $(1,1,2,1,1,2)$ & \cite[Lemma~17.3]{III}\\
prepared P & $(0,2,2,1,1,4)$ & \cite[Lemma~17.3]{III}\\
prepared P & $(1,1,2,2,1,1)$ & \cite[Lemma~17.3]{III}\\
prepared P & $(0,2,2,2,1,3)$ & \cite[Lemma~17.3]{III}\\
\addlinespace
prepared E & $(0,2,2,1,0,6)$ & \cite[Lemma~18.1]{III}\\
prepared E & $(1,1,2,1,0,4)$ & \cite[Lemma~18.1]{III}\\
prepared E & $(2,0,2,1,0,2)$ & \cite[Lemma~18.1]{III}\\
\addlinespace
prepared P & $(0,2,2,2,1,4)$ & \cite[Lemma~19.11]{III}\\
prepared P & $(1,1,2,2,1,2)$ & \cite[Lemma~19.11]{III}\\
prepared P & $(2,0,2,2,1,0)$ & \cite[Lemma~19.11]{III}\\
\bottomrule
\end{tabular}
\caption{All prepared rows, in the five groups of the proof.}\label{tab:prepared}
\end{table}

\subsection{The five unprepared comparisons}
\begin{lemma}[The donor and the opposite end \new]\label{lem:donor}
In every U row one can orient the arms so that a long occurrence of period $p$ in the fixed operand starts inside the penultimate housed arm mark, houses the last one, crosses the inner cut in the next mark and reads at least $(\theta-22)p+2$ letters from the beginning of the selected cancellation word $T$. The opposite, inward-facing operand has a different predecessor there or starts at that point. Number the whole marks from zero from the donor end, reflecting the window when necessary. At a two-anchor row the donor, protected and exterior marks on the two sides of the central cuts have indices $(4,6,7)$ for ten marks. For nine marks they have these indices if the donor flank is charged and $(3,5,6)$ if the receiver flank is charged.
\end{lemma}
\idea
At equality both central cuts strictly split whole marks, and these marks are consecutive since the intervening old side houses none. Two anchors give six distinct splits. All housed arm marks are at one end. With a marked anchor and an opposite clip the anchor houses two and the clip has normalized count two. With an empty anchor the donor clip has normalized count four. With two clips the counts are four and two. In the latter two cases a raw inward occurrence at the donor would house both the last housed mark and the following central split mark. The attained inner trim is therefore on the fixed factor. At the anchor the decision price gives the same occurrence. It must leave the shared stream to attain $\theta p$ and spends at most $(12p-1)+(10p-1)=22p-2$ letters before $T$. The read in $T$ thus has at least $31p+2$ letters. Starting further out would put two whole marks on its line. This proves the placement. The integer indices follow by inserting the six split labels between the housed marks. The uncharged end at nine still has its real bounding edit \cite[Lemma~15.1]{III}.

Write the selected words, reading the right operand inversely, as
\[
 X=\ell E R,\qquad A=\ell D T,\qquad B^{-1}=R^{-1}F T,\qquad [F D^{-1}]=[E^{-1}]
\]
in the old group. The donor reads $Y_0Dt$, with $Y_0$ a suffix of $\ell$, $t$ a prefix of $T$ and $|Y_0D|<22p$. Its phase at the start of $T$ determines a root $c$. The unequal predecessors make that point the actual onset of the $c$-line on the receiver. Its right endpoint is measured on the receiver itself. A word boundary also blocks the onset when the receiver has no preceding letter.

\begin{lemma}[The periodic comparison host \new]\label{lem:host}
Let the inward receiver word be $W=P c^m c' U$, with $W\in\Can_{r-1}$, $c'$ a proper prefix of $c$, $m\ge20$, $p=|c|$, and the displayed occurrence maximal at both ends. Then $H=P c^{80}c'U$ is old canonical with the same onset, end phase and blockers. For a preceding maximal guard $z$ in $P$ of root length $d$ with $11d\le|z|\le(n-31)d$, its maximal prolongations after its singleton turn in $W$ and in $H$ agree. Turning $c^{80}c'$ gives a positioned inverse occurrence $h$ in the resulting word $H^*$, with
\[
                 (n-101)p<|h|<(n-60)p .
\]
\end{lemma}
\idea
For the earlier host construction see \cite[Lemma~15.2]{III} and for the present hypotheses see Paper~IV, Lemma~{15.2}. Apply old IH~11 to two decompositions of the \emph{whole receiver}.
\[
 (P)c^{10}(c^{m-10}c'U),\qquad (Pc^{m-10})c^{10}(c'U).
\]
Choose exponent $80$. This retains $U$ including its first blocking letter if present. Two common tenths in the first twenty laps compare the old guard turns on $W,H$. The input $q_*=c^{80}c'$ has $80p\le |q_*|<81p$. Its inverse occurrence has length strictly between $np-|q_*|-20p$ and $np-|q_*|+20p$ by ART, Lemma~4.35 and Corollary~4.36. On the fixed receiver a long actual onset $b$ satisfies $\theta p\le|b|\le(n-w)p$. Its own positioned inverse satisfies $(w-20)p<|h_b|<(n-\theta+20)p$. Both inverse intervals lie within the ordinary Type~2 range. For the return with a changed left context the splice retains the left blocker, phase and full suffix of the positioned inverse (Paper~IV, Lemma~{15.4}).
\begin{lemma}[Single-tenth locality \new]\label{lem:local}
Let $PzS\in\Can_{r-1}$ satisfy the family condition, and let $z$ be a long occurrence. Write the result of its singleton turn as $P'\widehat z S'$, using the maximal prolongation of its remainder. There are factorizations
\[
 S=J_0T_0,\qquad S'=N_0T_0
\]
in which $J_0$ contains no tenth power of a current root. Given a whole mark after $z$, the facing blocker of $\widehat z$ precedes every whole mark following that mark.
\end{lemma}
\idea
For $s=10$ the two bounds needed are $4s+\tau+2\le\theta$ and $|z|+(2s+\tau+2)d\le nd$ for the period $d$ of $z$. They follow from $52\le\theta$ and $32\le w$. If the hat stops in the facing side, the lost part is in the swallowed side. Otherwise the positioned inverse turn puts the swallowed part and prolongation in one side. Thus the next whole mark and the following blocker give the comparison of \cite[Lemma~15.3]{III}.

\begin{lemma}[Entry into the donor line \new]\label{lem:entrant}
In the unprepared or empty Type~4 placement, let the phased donor of period $p$ contain $GwG$, with a letter in the preceding mark and more than $\eta$ letters in the next. Assume the stream cyclically eleven-free of rank $r$. The receiver reads the inverse stream, a lost side and a left-blocked onset of length $L_R>31p$ on the same forward line. No earlier long occurrence of period $d$ enters this onset from a guard with overlap $<11d$, swallowed side $<10d$, visible arm $<12d$ and lost side $<10d$, or from a start in that arm or lost side.
\end{lemma}
\idea The housed tenth gives $p<10\rho$. Agreement with the mark gives $p=\rho$ or $p>9\rho+\eta$ by periodic overlap. In the equal case the blocker gives $G=1$. The penetrations give $\mu+2|G|+\eta+2<v+p$, hence $|G|+\eta<p$. In the prepared spelling invert the cancelled prefix on the inverse power to locate these very intervals on the forward line.

Write $J'$ for the letters read on the onset. The four exterior costs total at most $43d-4$, so $J'\ge10d+4$. A full onset contains a donor tenth, forcing $d<10p$ and agreement over $p+d$ letters against the unequal predecessor. Thus $J'<\min(11d,11p,p+d)$, and a tenth gives $9d<p<10d$. A start in the arm or lost side would require $J'>31d$.

Translate the housed mark and the onset read on their common phased line until the starts differ by at most $p/2$. For $p\ne\rho$, $9\rho<p<10\rho$ gives a common length at least $p/2>d+\rho$, hence $d=\rho$ with the forward orientation. Only now apply the inverse-gap price, at most $(31\rho-1)+3(\rho-1)+(11\rho-1)=45\rho-5$. With empty gap only two inverse pieces are needed. For $p=\rho$ the gap is empty and the read contains a full donor lap. An inverse-mark interval of length $2d$ contains $d$ letters on one side of the cut, impossible. The total is then $<(31+4+11)d=46d$. In the return comparison $L_R-11p>20p$ still leaves a separating tenth.

The part of the first split mark before the cut exceeds $\eta$ letters, since the rest lies in a side of length $<10\rho$. Its onset on the receiving word is the actual maximal one, with its own terminal blocker. Lemma~\ref{lem:entrant} excludes a distinct earlier entrant. For the two-anchor placements the real exterior edit at the receiving end gives the comparison even when its flank houses no mark. For a marked anchor opposite a clip and for two clips use the untouched innermost mark of the clip and the tenth in the central split. For an empty anchor take the clip of normalized count four as donor. At a fixed clip a start in the arm or lost side would need $>31d$ on the actual onset in its own period $d$. For the placements compare \cite[Lemmas~15.4--15.6 and Proposition~15.7]{III}. For the return with only $L_R>31p$ use Paper~IV, Lemma~{15.4}. The eighty-lap return identifies the singleton hat and blocker at the last common label, so all supported readings agree. We check the outgoing edge separately.

At a complete receiver take the selected guard. Its raw outgoing edge is absent or isolated. A successor starting before the second raw tenth ends costs $<11+10+12$ periods or crosses two more marks to escape. On the fixed operand the successor can be kept with each raw minimizing choice, by certification with the far bit off and $\capC+21\le U$ if the edge is active. Thus the complementary minimum cannot increase. In a tie the exterior minima with the inward bit off give the same phased endpoints and marked arcs. Keeping the guard therefore requires strict shortening by the immediate inward successor, independent of the exterior choice. Absence gives none and Lemma~\ref{lem:entrant} excludes earlier starts. A start strictly inside the onset with at least $11p$ letters left violates maximality by overlap, whether it stops there or continues. A later start beyond $L_R-11p>20p$ is separated by the first onset tenth. At the onset itself the actual positioned singleton restores the guard with its blocker and gives zero shortening.

At a clip take the last label $z$ starting before the end of the untouched innermost mark $I$. Such labels end before $I$ in both words, so the common list includes the bounding edit. Indeed a start in the clip before that end would stop short or cross both central marks on raw, and needs $>31$ periods on the fixed onset. The tenth in $I$ and the receiver split tenth $H$ isolate the raw outgoing edge, since escape from before the end of $H$ crosses the donor split and housed mark. A later fixed start is separated by $I$ and the onset tenth. Earlier starts are excluded as above.

If the successor is the long onset $b$, turning $z$ preserves $b$ with its predecessor and right context by $I$, and the actual return at $b$ preserves $z$ with its blocker. Splice the singleton prefix at $z$ through $H$ to the suffix after $H$ of the singleton at $b$. Old IH~11 and uniqueness give the same double turn in either order since the left and right multipliers act on opposite ends. The unchanged left and right anchors identify both positioned hats with their blockers. Thus for either choice at either label its side word is unchanged by toggling the other. This isolates the fixed outgoing edge too (Paper~IV, Lemma~{15.6}). Certifications cannot pass it, so the common readings and marked ties transfer the bounding edit even if $z$ stays. This contradicts the empty decision. See Paper~IV, Proposition~{14.14} and Lemmas~{15.1}, {15.5} and~{18.1}.

\subsection{A turn on the fixed operand}
In a prepared product orient the specified arm inwards. Turn the maximal seam end $Z$ of period $\sigma$ in the fixed canonical operand $A$. Here $Z$ denotes this occurrence locally. Write $W$ for the result and $q^*$ for the prolongation of its inverse remainder. The guard is the exterior bounding occurrence. When the two-tenth separation is available on the near side, only the far neighbour can affect the length at $q^*$.

\begin{lemma}[The comparison domain, $K2'$ \new]\label{lem:shield}
Let $W$ be old canonical. Suppose one long member $q^*$ has measure at most $n-53$ and all others satisfy the family bound. On the near side suppose there is no neighbour or that two disjoint current tenth powers separate $q^*$ from the neighbour with no intervening long occurrence. Then the family assertions, the four side laws and the integral comparison of Lemma~\ref{lem:i2} hold. If in addition $W$ comes from an ordinary turn on the fixed operand $A$ at a site of length $>(H-103)\sigma$, with $q^*$ its positioned inverse and $|q^*|<(H+103)\sigma$, then $\D(W)=A$. The result holds at either end.
\end{lemma}
\idea By \cite[Lemmas~19.6 and~19.7]{III} the individual estimate is $|q^*|<(H+103)\sigma$. The near neighbour ends before the separating tenths, since a start in the intervening stream costs $<12+10+11=33$. Thus only one active face is charged. The tests are
\[
 H+103+21+32\le n,\qquad 53-21-20=12>11.
\]
Use the eleven periods following the first ten on the bare complement from the shielded end. This allows ten periods at that end and $31$ on the active end. The inverse restores the specified position. For Lemma~\ref{lem:at} we also need the integral property (P). At the exceptional member charge only its active face. At every other member use the two physical overlaps in the same word as in Lemma~\ref{lem:i2}, also on removal. Restriction to a sublist and toggling a symmetric difference retain these positioned comparisons. The shielded end supplies the aligned mark for the tie and the other end uses the ordinary overhang bound. Only $W$ needs this shield. The scan word $X$ is ordinary even at the partial crossing. The shorter argument uses the fixed-word bound $n-106$. At a complete end only the splice and inverse turn use $W$. At a shorter end the joint estimate gives $\max(H+36,H+52)\le n-106$.

\begin{lemma}[The far neighbour, $J^*$ and S5 \new]\label{lem:far}
Only in the two one-terminal rows do we use the following shorter-end conclusion. For the shorter of the two inverse ends in the five-mark placement, suppose the split tenth separates the near guard from that inverse. Then all kept readings of $q^*$ are $<U\sigma$. For the joint estimate let $t_0=|q^*|$ and let $G$ be the gain in letters when the far neighbour $f$ turns. Let $S_1$ be the overlap of $Z$ with $f_A$ in $A$, and $T_2$ that of the new $q^*$ with $\widehat f$ in $W_f$. Write $\varphi_A$ for the net far extension of $Z$ from the bare inverse endpoint. For the large-gain comparison assume $G>10\sigma$. The following conditions are incompatible.
\[
 |T_2|\ge1,\qquad G-|T_2|+\varphi_A>|S_1|,\qquad
 G+\varphi_A\ge10\sigma .
\]
\end{lemma}
\idea Keep the two words $W,A$ and their other two choices $W_f,A_2$ in one coordinate system on the periodic line. The individual far-off reading is $<(H+36)\sigma$ by the joint bound $h_L+h_R<(n+72)\sigma$. Retain the actual extension on the shorter side in that sum. The middle costs $<40\sigma$, the stripped fraction with its two adjoining parts $<12\sigma$, and the other extension $<10\sigma$. Thus
\[
 2t_0<(n+62)\sigma+\varphi_A,\qquad
 \varphi_A<10\sigma,\qquad |T_2|>G-10\sigma .
\]
Here we refine \cite[Lemma~19.8]{III}. The last bound removes the triangle side from the gain. Computing the endpoint in $A_2$ in both orders gives $\varphi_{Af}=G+\varphi_A+\Delta_Z$, where $\Delta_Z$ is the change of length of $Z$ on turning $f_A$.

Under the three displayed conditions the segment from line coordinate $t_0+G-|T_2|$ to the start of $f_A$ is nonempty. In $G_{r-1}$ it represents the interval between the two corresponding vertices on the neighbour line. Splice $W_f^{-1}$ to $A$ along the common tenth on the seam line, which fits by the last condition. Splice again along a tenth more than $22$ periods into $f_A$. One word uses the intervening segment, the other follows the neighbour line directly. They are canonical and equal in $G_{r-1}$. By IH~8 they agree literally, extending $\widehat f$ one letter beyond its blocker.

For $n\ge345$, $t_0+G<(H+57)\sigma\le U\sigma$. Below this, $U-H-36\ge16.5$ and a reading $\ge U\sigma$ would give
\[
 \varphi_A>(2U-n-104)\sigma,\qquad G>(U-H-36)\sigma .
\]
In particular $T_2$ is nonempty and $G+\varphi_A>10\sigma$. At $343$ we have $\varphi_A>9\sigma$. A gain $G\ge20\sigma$ would give $|T_2|>10\sigma$ and $G-|T_2|+\varphi_A>|S_1|$ since each overlap is below $11\sigma$. The bridge excludes this, so $t_0+G<227.5\sigma<228\sigma$. For $333\le n\le341$ the middle condition must fail, so $G\le|T_2|+|S_1|-\varphi_A<22\sigma-\varphi_A$. Hence
\[
 t_0+G<\frac{n+106}{2}\sigma-\frac{\varphi_A}{2}
 <(n+105-U)\sigma\le U\sigma .
\]
At $333$ the intermediate bound is $(439\sigma-\varphi_A)/2<219\sigma$. An un-certification would require a reading strictly above $U\sigma$.

\begin{proposition}[The prepared cases \new]\label{prop:prepared}
None of the twenty-one rows of Table~\ref{tab:prepared} occurs.
\end{proposition}
\idea We give the comparisons in the five groups of the table, keeping the arm and the bounding edit on the same realization.

\emph{Six one-arm rows.} Equality requires $2+2e$ on the sole arm. A positive facing side at the missing end locates the exterior edit even with no visible flank. Restore the two trims and the hidden part of the ordinary seam by Lemma~\ref{lem:hidden}. The blocked end has more than $(H-124)\sigma$ letters. For proper forward Type~4 use the calculation on the surviving operand with its actual two products, independently of the improved row caps. Lemmas~\ref{lem:price} and~\ref{lem:f8} force the guard to turn on the fixed word if the arm houses a mark at an anchor. At a clip the outer entry and one untouched mark leave at most two after the debit. This gives at most $2e$. The two rows with $j=0$, $s=2$ require Type~3. Two visible ordinary sides expose a positive remainder, literal order has no sides and Type~4 has at most one. A hidden proper remnant still gives the blocked-end test. With empty remnant the first loss is one side and the other lies in a side or in $K^{-1}E_2$ with $K$ a suffix of $D_3$, giving $<12+20+11=43$ periods.

\emph{Two one-terminal rows.} Here $f+e=1$. Equality with at most one terminal charge forces $\delta=0$ and $j_h=j=1$. Both arms and all three middle pieces are visible. Forward order would give the three consecutive whole marks of proper Type~3 excluded by Paper~IV, Proposition~{19.3}. A tenth in positive excess gives literal stripping by Paper~IV, Lemma~{17.2}, losing both sides. Neither a literal spelling nor an empty remnant supplies the pieces. Below a full relator the ordinary cuts split $i,i+1,i+3,i+4$ about the housed mark $i+2$, all five whole in the copy (Paper~IV, Proposition~{17.1}). Turn the two fixed factors separately. Their inverse lengths sum to less than $(n+72)\sigma$. Choose the shorter. The split tenth isolates its near end, so Lemma~\ref{lem:far} bounds every kept reading by $<U\sigma$ and keeping is admissible.

At a complete end the positive facing side locates the guard $z$ even without visible flank. The prefix through $z$ and its blocker is common to $X,A,W$. The split tenth is shared by $X,W$, and the next split and housed mark prevent inward escape on the raw copy, isolating $z$ in $X$. An intervening reading in $W$ costs $<11+10+12+11=44$ periods. Toggling $q^*$ preserves the kept guard by the split tenth. Thus the kept minimum agrees, the turned minimum can only decrease and in a tie the same minimizing left readings give the same marked cut. The turn in $X$ forces a turn in $W$. But the first turn at or before $z$ changes the shared prefix by visibility of its first $21$ periods, contrary to $\D(W)=A$ (Paper~IV, Lemma~{19.11}). With two complete arms $\Omega=0$. In the mixed case a mark housed at the complete arm already contradicts the protected arm test by the blocked ends and positive facing side. Thus at a clip three housed marks pay one debit. The actual outer trim touches at most two, leaving an untouched tenth and the split tenth for the clipped comparison below.

\emph{Seven equality rows.} A literal spelling has no side slot, whereas every row here has a visible side. In forward order the periodic remnant houses a mark. With two positive arms, splice at its tenth using old IH~11 to recover $P_s v S_s$ with the original contexts and bare excess. On the literal cuts the left survivor extends the old one and the right survivor stays at its cut, so both arms remain positive with the same clips. Retain the fixed operands and exterior edits and take fresh maximal trims. The caps on this spelling without a middle side give $\Omega'\le2e$ against demand $\Omega'\ge1+2e$. With one arm, $s=2$ and $j=1$, use the original Type~3 spelling with $D'_3=Q_1\ne1$, $Q_2=E_3$, $t=Y$, so $D_3=Q_1E_1K$. Here $t$ is a suffix of $u$ and it is $u$ that satisfies $|u|>(n-20)\sigma$. Equality spends the housing in the remnant $t$. The start of $D'_3$, its end, and the end of $E_3$ strictly split three distinct marks in that order, before the housed mark. The first three marks after the initial split are whole in $D'_3E_3t$. They give the $V_0^2w$ excluded by \cite[Proposition~19.3]{III}.
In ordinary order compare respectively the surviving anchor, surviving clip, anchor incident with the side, end incident with the side, clip incident with the side, anchor and clip of normalized count two. At this specified end take the arm--side split $J_0$, the side--fraction split $J_1$ and the housed mark $J_2$. The bordering whole mark opposite confines the extension, since otherwise it houses two. Splicing on the retained tenth locates the near blocker in $W$ beyond the protected tenth of $J_0$.

\emph{Comparison at a specified end.} Use the individual estimate, without minimizing over ends. Write $U_0$ for the maximal factor occurrence in $A$. We have $|U_0|>(H-103)\sigma$ and $(H-51)\sigma<|q^*|<(H+103)\sigma<(n-20)\sigma$. In $W$ keep the maximal inverse about the actual remainder with its phase, both blockers, endpoint and full remaining suffix. The ordinary inverse returns $A$. Use $X$ at depth $d_C$ or the actual partial word of bound $\capC+31$.

At a complete arm take its facing edit (on the right the retained next edit at the final cut). The exterior cuts restore the facing power. The guard and blocker are common to $X,A,W$, four raw marks isolate the outgoing edge in $X$ and $X,W$ share the split tenth before $q^*$. From the guard to $U_0$ in $A$ the swallowed side, stream and lost side cost $<10+12+10=32$ periods. To $q^*$ in $W$ the cost is $<10+12=22$, with $<10$ more in forward order. Thus Paper~IV, Lemma~{19.12} applies. At a clip use the actual trim with $h_i=2+o_i$. The untouched and split powers separate the decisions. Retain two more inward raw marks in the vacant case. Other readings in $W$ cost at most $H+52$, so apply the shield there only (Paper~IV, Lemma~{19.13}). These comparisons refine \cite[Lemmas~19.9 and~19.10]{III} and contradict fixedness.

\emph{Three empty Type~4 rows.} Retain the two losses at the very cut being counted. In the short alternatives the relevant losses are shorter than twenty and ten periods, or are recovered from the common cancellation suffix of the first old side. The blocked-input estimate gives the protected cap $2e$. In the long alternative write the selected cancellation as $K=K_1D_3$. On the two fixed operands the prefix $K_1$ is read after the two input sides of the old triangle, with different predecessors. On the right the identification uses the actual spelling $R_t^{-1}E_2^{-1}K=S_s^{-1}s^{-1}$, where $s$ is a suffix of the original seam and $|s|<20\sigma$. This locates the comparison on both operands.

A donor is forced as in Lemma~\ref{lem:donor}. Let its period be $p$ and the marked root length be $\rho$. If $p=\rho$, then $G=1$. At the donor arm cut $c$ the preceding $v=10p+\eta$ letters (here $p=\rho$) are a rotation $(a')^{10}a'_0$ on the donor line, $0<\eta<p$. Mark successive entire laps on that phase in the same window. The cut $c$ is now an endpoint and earns zero. For the new starts $q+h+iv$, $\delta'=1$ exactly for $h=0$. A fraction housing a new mark cannot continue for $p$ letters past it. The blocks of length $p$ at offset $v$ and at its shift by the fraction period would give a nontrivial rotation of the same primitive word. Apply this also at the opposite end. If $h>0$, charging both ends would give $h<p$ and $v-h<p$, impossible. Thus $t'_*\le1+\delta'$. At most four exterior cuts can split labels, leaving four consecutive whole marks in the copy. Recompute the trims and arm cap on this grid. The two-reader test on $K_1$ still gives $\Omega'\le2+2e$. Now $D'\le5-2e$ because $c$ earned zero, so the exact tally forces $\Omega'\ge3+2e$.
For distinct periods $9\rho+\eta<p<10\rho$. Every donor interval of length $p+10\rho<(19/9)p$ contains a translated tenth. The common cancellation prefix therefore carries a read of length $j_0>(53-12-19/3)p=104p/3>31p$. On the receiver the actual onset at $K_1$ has $L_R\ge j_0$. Use the inverse-gap bound to exclude earlier entrants. At a complete end take the facing edit (the retained next label on the right). The strict shortening test fails by the separating tenth or the actual return. At a clip the outer trim touches at most $1+o$ of the $2+o$ housed marks. A raw inward entrant would have to cross both central marks, and a fixed one needs $>31$ periods on the onset. Thus the innermost mark is untouched and the two-label comparison above isolates the outgoing edge also at this clip.

\emph{Three rows with one unit of slack.} Here $\Omega=2e$. A housed forward remnant or a tenth in positive excess gives the literal recount above. With ordinary housing the single loss leaves at least three inner splits. Choose an end with both inner splits and intact exterior cuts, opposite the defect or either end for a lost terminal charge. The opposite bordering mark and the specified-end comparison suffice.

With $j_h=0$ all four cuts split consecutive whole marks $J_0,\ldots,J_3$. In ordinary order extend the fraction $Q$ from $J_1$ to $J_2$ on its phase. The extension $I$ has length $<12\sigma$ and cannot meet both outer marks, else it houses two. If it contains a tenth, read from an end with untouched outer mark. Copies displaced by $40\sigma,80\sigma$ end before $112\sigma<(H-41)\sigma$. Old IH~11 splices at the first and determines the prefix at the second. Tracing back the displacement locates the blocker of $I$ after the outer mark, so the specified comparison applies. Thus $I$ is tenth-free. In proper forward Type~3 write $X=L_0D'_3E_3tS_s$ with $t\ne1$. The extension ends at the blocked join to $S_s$ and cannot house two marks. Hence it costs $<12\sigma$ and is a suffix of $u$. A tenth again gives the literal recount.

Return in either case to the original left triangle, whichever end proved tenth-freeness. Write $P_s=L_0D_1$, $D_2Y_s=c^{-n}$, $A=P_sU_0S'$ and $Y_s^{-1}=U_0B$. In the old product
\[
 (L_0D_3Y_sP_s^{-1})\cdot(P_sU_0S')
\]
Cancel $P_s^{-1}$ against $P_s$, then $U_0^{-1}$ against $U_0$, using $Y_s=B^{-1}U_0^{-1}$. Further cancellation would extend $U_0$. Since $|B|>(H-41)\sigma$ the old triangle trims $<10\sigma$ there, retaining $L_0D_3$ and a remainder longer than $(H-51)\sigma$. In ordinary order restoration of the common trims puts $Q$ on the inverse line. Meeting $J_0$ would house $J_1$ in $I$.

In forward order $u=Y_s^{-1}s_1$, $D_3=D'_3E_1K$, $s_1=K^{-1}E_2t$. Backward prediction prolongs the inverse through $K$. One more letter would cancel at the reduced join, and $D'_3\ne1$ supplies a predecessor even for empty $K$. Thus the inverse starts immediately before $K$. The common prefix through $L_0D'_3$ contains $J_0$, leaving only $E_1$ before the inverse. Since $|K|<|s_1|=|u|-n\sigma+|D_2|$,
\[
 |q^*|<n\sigma-|U_0|-|D_2|+|K|+10\sigma
 <|u|-|x|+10\sigma<(H+81)\sigma .
\]
Apply the specified comparison at this left end, retaining the two additional marks at a clip (Paper~IV, Lemma~{19.14}). See Paper~IV, Lemmas~{19.8}, {19.9}, {19.10} and~{19.13}.

\begin{proof}[Proof of Theorem C]
In the absence of a properly contained long occurrence the prefix, rank-two and rigid cases were excluded in Section~\ref{sec:price}. The count of Proposition~\ref{prop:ledger} leaves precisely the unprepared sites and the prepared rows just excluded. This proves Theorem~C. For the assembly see Paper~IV, Propositions~{2.2} and~{19.15}.
\end{proof}

\section{The middle and the induction step}\label{sec:step}
\subsection{Letter periods}
A letter word is cyclically reduced, is not a power of a letter, cyclically contains a tenth power of a letter and cyclically contains no tenth power of a rank-two root. At rank two every period in question is marked or is a letter word \cite[Lemma~20.21]{III}.

\begin{lemma}[The rank-two seam, $20.24^*$ \new]\label{lem:letter}
For rank-two product or prefix data, prefix data have $Z\in\SCan_{n-\dd,2}$. For product data there is $C_1=Lm_1m_2m_3R\in\SCan_{n-\dd,2}$ with $\can_2(C_1)=C$, $L$ a prefix of $A''$, $R$ a suffix of $B''$, $m_1,m_3$ powers of letters and $m_2$ a power of a letter or a rank-two fraction. Empty end pieces are allowed. No window in the middle has letter period.
\end{lemma}
\idea Take $Z$ if bounded. Otherwise run the seam sequence with flank bound $\lambda$ at depth $\dd$. The tests are $2\dd+142\le n$ and $\lambda\le n-\dd-40$. Reduce first the left product with the complement and then the product with the right context. The second cut is in the surviving complement, the new syllable or the surviving prefix. This gives the three pieces in place of the selection in \cite[Lemma~20.24]{III}.

The rank-one comparison uses seven laps and at most three boundary laps. In the kept-remainder comparison of \cite[Lemmas~20.22 and~20.23]{III}, account for the final truncation. With $\kappa_0^{(2)}=n-\dd$ the length in periods exceeds
\[
 n-\kappa_0^{(2)}-6\tau-2=\dd-62=33>22=2\tau+2.
\]
The retained tenth determines the phase. The end comparisons of \cite[Lemmas~20.25 and~20.26]{III} then exclude the letter window. They use $H+52\le U$ and $7+3=10$.

\subsection{The unchanged ends}
For $X=L_0MR_0$ write $\mathcal W(B)$ if each current fraction $X=UzU'$ of period $b$ with $|L_0|<|U|+21b$ and $|Uz|<|L_0M|+21b$ has $|z|<Bb$.

\begin{lemma}[The seam window, $W^*$ \new]\label{lem:wstar}
Turn the maximal occurrence $u$ of period $p$ in $PuS\in\Can_{r-1}$ with $\Lambda(u)\ge10$ and $n-q<\Lambda(u)<n+h_0$. Suppose $q,h_0,B$ are integers,
\[
 20\le q,\quad 11\le h_0\le20+q,\quad
 B\ge\max(83,20+q,q+31,h_0,53).
\]
The result has the form $L_0MR_0$ with $L_0$ a prefix of $P$, $R_0$ a suffix of $S$, $M$ $(20+q)$-free of rank $r$, and $\mathcal W(B)$.
\end{lemma}
\idea In \cite[Lemma~20.18]{III} only the literal high complement $u=a^nv$ combines the two end allowances with $h_0$. If the overlap with $v$ reaches $11\min(p,b)$, the lines agree. Any extension beyond $v$ would extend $u$. Thus the reading is shorter than $h_0$ periods. For a shorter overlap it costs less than $21+11+21=53$. The low remainder and the short forward and empty cases use the first three bounds on $B$.

\begin{lemma}[The last clause, $\mathrm{LC}^*$ and G2 \new]\label{lem:last}
For product or prefix data, if $\can_r(Z)=A''MB''$, then $\can_r(Z)=Z$. In particular a fraction $x_aEx_b$ crossing the original seam with measure $>\mu_0$ precludes this output.
\end{lemma}
\idea Every occurrence above $\lambda+10$ crosses $E$ with two positive arms. Above $\lambda+21$ the maximal one is unique, since two would overlap by more than eleven periods of the shorter root. Up to $n-\dd$ use Proposition~\ref{prop:single}. For the interval $(n-\dd,\mu_0]$, turn the unique excess. The result is bounded by $\lambda+21$. The two words lie in $\Fam$, so Lemma~\ref{lem:at} and class constancy give $\can_r(Z)=\D(Z)$. With both ends unchanged the short-middle estimate of \cite[Lemmas~20.16 and~20.17]{III} forces the decision to fix the word. The two faces cost $<21$ each and the middle $<10$, hence the crossing costs $<52\le\theta$.

Above $\mu_0$ run with flank bound $\lambda$ at $d=n-\mu_0$. Here $d=83$. The three-shape test uses $102\le20+d$. Use the first entry into $\SCan_{\mu_0}$, whose preceding actor satisfies $(n-d)p<|u|<(n+102)p$. In Lemma~\ref{lem:wstar} take $q=d$, $h_0=102$, $B=d+31$. If this entry exceeds the evaluation bound, it cannot be a stopping word since $\lambda+40\le n-\dd$. It has the actual inherited ends and middle $Q_aQ_b$, with $Q_a$ ten-free and $Q_aQ_b$ forty-free. The unique excess crosses this middle, and by \cite[Lemmas~5.2 and~5.3]{III} one more turn brings it into $\SCan_{\lambda+21}$. Single-turn invariance again identifies its decision with the canonical result.

Apply the fixed-end argument of \cite[Lemmas~20.19 and~20.20]{III}.
With fixed ends the result would therefore be the seam word. Its middle must house the disjoint old arms of combined length $>(n-d-40)p$, but their length is $<2(20+d)p$. This contradicts $3d+80\le333\le n$.

\begin{corollary}[Product and prefix triangles \old]\label{cor:tri}
The statement on the middle and IH~10 and~12 hold at rank $r$.
\end{corollary}
\idea If $C=Z$, take $P=A''$, $M=E$, $Q'=B''$. A tenth forbidden modulo rank $r$ would already be forbidden modulo rank $r-1$ in the old side. Now suppose $C\ne Z$. A forbidden tenth in the middle has primitive period in $\Cycl_{r-1}$ by nesting. In the marked case choose the mark of Lemma~\ref{lem:exmarked}. Theorems B and C contradict one another on that very window, as in \cite[Proposition~2.2]{III}, and Lemma~\ref{lem:letter} covers the remaining rank-two case. Lemma~\ref{lem:last} gives compatibility when both ends remain. As for \cite[Lemmas~20.4--20.6]{III}, use the products $(A,B)$, $(C,B^{-1})$ and $(A^{-1},C)$ to obtain the three free sides at the old cancellation. For the extra letter adjoining an old input side, a forbidden tenth would leave nine copies in that side. This contradicts nine-freeness at rank two. In higher rank two copies already contain a marked tenth by ART, Lemma~4.7. Choose the triangle and its inverse together. For a prefix apply the middle assertion to its old prefix triangle and use IH~10 and IH~9 to obtain the two free sides. See Paper~IV, Lemmas~{20.19}, {20.21}, {20.22}, {20.27} and~{20.4}--{20.6}.

\subsection{Proof of Theorem A}
\begin{lemma}[The three-shift contexts \new]\label{lem:contexts}
Let a long occurrence $u$ start at $p$ strictly inside a power $V^N$ with $V$ primitive in a word of $\SCan_{n-w,r}$. If $p+|u|+4|V|$ does not exceed the end of the power, every certification or un-certification sequence to the right starting at $u$ has last start $<p+3|V|$. There is a reflected statement to the left. More precisely, take two family words $W=DV^NE$, $W'=D'V^{N'}E'$ with $V$ primitive and $W[s,e)=W'[s',s'+e-s)$. Let $u=W[a,b)$ be long with $s<a<b<e$ and put $a'=s'+a-s$, $b'=a'+b-a$, $v=|V|$. Assume
\[
 |D|<a,\quad b+3v<\min(e,|D|+Nv),\quad
 \max(s',|D'|)+3v<a',\quad b'<|D'|+N'v .
\]
If the second following long occurrence in $W$ exists and ends before $e$, and the second preceding one in $W'$ exists and starts after $s'$, then the copy is long and the decisions agree.
\end{lemma}
\idea
As for \cite[Lemmas~6.15 and~20.10]{III}, use the two strict boundaries. Translate the neighbouring members with their two blockers. A sequence reaching the third shift contains all four translates. If the first neighbour precedes the first shift, let $k\ge2$ be the index of that shift. The shifted-member test gives $m(i)=m(i+k)$ for $2\le i\le2k-2$. For $k=2$ it would give $m(2)=m(4)$, although the entries are $2,1$. For $k=3$ it would give $m(3)=m(6)$, whose entries are $1,2$. For $k\ge4$ the comparisons at $i=2,\ldots,k+2$ contradict overlap-freeness. If the first neighbour is the first shift, the four translates are consecutive. The side-choice comparison in \cite[Lemma~6.13\textup{(a)}]{III} excludes this arrangement using $m(1)\ne m(2)$ and $\lambda_1-\lambda_2\ge\varepsilon$. The next long occurrence bounds the last tested member and its neighbouring turn, so the comparison has the same witnesses after changing the remote suffix. The left context follows by inversion. In the interior comparison the third forward shift and its following blocker in the first word, and the third backward shift and its preceding blocker in the second, lie within both the power and the common text. These give the two contexts. The second following long occurrence in the first word must end strictly inside the common text, and the second preceding one in the other word must start strictly inside it. Under these hypotheses \cite[Lemmas~20.30 and~20.31]{III} compare the winner decisions at corresponding positions, including the marked tie when the shortest lengths agree. At a physical end use the one-sided comparison for a common prefix containing the tested occurrence, or invert for a common suffix. In the marked case the prefix ends in eight periods and the occurrence starts at most one period into those eight. In the rank-two letter case it starts at or before three aligned final laps whose period contains a letter tenth.
In the marked chain of \cite[Lemmas~20.32--20.34]{III} at step one compare $(1,2),(2,3),(0,1)$ on five shifts numbered locally from zero, with first sequence index at least one, the fourth successor supplying the right junction. Their costs are $<22,<22,<32$. For larger steps use the interior centres of Lemma~\ref{lem:face2}. The other tests are $L+21\le U$, $41\le\theta$ and $H+52\le U$. Equal lengths carry the cut as well as the phase. On exchanging the centre choice the two initial marks exchange their roles. Inverting either comparison reverses the arcs and inverts their labels, preserving the comparison of the two sets in the tie rule.

\begin{proof}[Proof of Theorem A]
Put $W_1=L_1V^{10}R_1$, $W_2=L_2V^{10}R_2$ and $Y=L_1V^NR_2$. Old IH~11 first places $Y$ in $\Can_{r-1}$. Every long occurrence meets the stream in fewer than two periods of $V$. Comparing with an end word or with a copy inside $V^{10}$ gives the semicanonical bound $\lambda$. It suffices to show that every such occurrence is kept. Let $j$ be the first period boundary at or after its start and $j'$ the last within the periodic block at or before its end, measured from $|L_1|$ (with the endpoint convention if it meets an outside context). If the occurrence starts at or before the third boundary, use the left comparison. If it ends at or after boundary $N-3$, use the right comparison. The one-sided tests of \cite[Lemma~20.37]{III} compare with $W_1$ and $W_2$, respectively. In the remaining case $j\ge4$, $j'+4\le N$ and $j-1\le j'\le j+1$. The common block from boundary $j-4$ to boundary $j'+4$ has seven to nine periods. It fits in $V^{10}$ with one whole period to spare before it. Place its copy one lap into $W_1$. The block extends strictly past the third forward translate in $Y$ and begins strictly before the third backward translate in $W_1$. The first two translates in each required direction carry both blockers. By endpoint order, the second following neighbour in $Y$ ends strictly before the common block ends, and the second preceding neighbour in $W_1$ starts strictly after its copy begins. The strict three-shift comparison now gives the decision in $W_1$. Since the turn sets of both fixed words are empty, all these decisions keep the occurrence \cite[Lemma~20.11]{III}. For the marked comparison and the splice see Paper~IV, Lemmas~{6.16}, {20.10} and~{20.11}.
\end{proof}

\subsection{Choice of a conjugate}
Put $t=n-\dd-10$ and $s_+=\max\{s,0\}$. For a reduced word $Z$ put
\[
 E(Z)=\max_{\mathcal I}\sum_{(u,a)\in\mathcal I}(\Lambda_a(u)-11)_+ ,
\]
where the occurrences $u$ in $Z$ are pairwise disjoint, each read on a specified root $a$ of rank $r$. They need not be maximal. The empty family gives zero, and a positive summand requires $11|a|<|Z|$, so the maximum exists. Energy is monotone on subwords.

\begin{lemma}[Disjoint fractional powers \old]\label{lem:energy}
For a reduced join $PQ$ one has $E(P)+E(Q)\le E(PQ)\le E(P)+E(Q)+11$. Adjoining a $10$-free end of rank $r$ on either side costs at most $10$. If $U$ is a subword of an old canonical word, then $E(\can_{r-1}(U))\le E(U)+40$. If $U$ is read on a current root $a$, then $E(U)\le(\Lambda_a(U)-11)_+$.
\end{lemma}
\idea
Families on the two sides combine, and at most one occurrence crosses the cut. Splitting it costs at most $11$, or less than $10$ upon deleting its part in a free end. Old subword canonicalization leaves a subword with two free ends or gives four free pieces. Inside a fractional power, periodic overlap forces every positive summand to have the same root length as the outside reading \cite[Lemma~20.12]{III}.

\begin{lemma}[Choice of a conjugate, $E''$ \new]\label{lem:conjugate}
If $A$ is any word with $A^n\not\equiv1$ in $G_r$, it has a conjugate in $G_r$ of one of the following forms.
\begin{enumerate}
\item[\textup{(a)}] $B=XWX^{-1}\in\Can_{r-1}$ with $W$ cyclically reduced and $30$-free of rank $r$.
\item[\textup{(b)}] $Y\in\Cycl_{r-1}$ with every positive power $Y^K$ $t$-bounded of rank $r$.
\end{enumerate}
\end{lemma}
\idea
Choose an old canonical conjugate $B=XWX^{-1}$ of $A$ in $G_r$ with $E(B)$ within strictly less than one of the infimum over such words. Unless (a) holds, mark a $c^{30}$ in the cyclically reduced core $W$. The old triangle for $B\cdot B$ swallows two $10$-free ends of $W$, leaving its middle $M$ with the marked $c^{10}$. Old IH~11 splices there to give old canonical forms of $B^N$ containing $(MD_3)^{N-1}$, where $D_3$ is the third side. Thus $Y=MD_3$ is conjugate to $B$, its tenth occurs canonically, and survival gives $Y\in\Cycl_{r-1}$. The free end costs $10$, so $E(Y)\le E(B)+10$. If a power of $Y$ violates the bound on a root $a$, the offending reading has length $<|Y|+|a|$ by periodic overlap and survival of $Y^n$.
Retain the saving $E(v)\le\pos{|q-n|-11}$ for the complement of a reading of measure $q$. Rotation costs $11$ and the other part $R$ has energy at most $E(B)+32-q$. Canonicalization of two subwords costs $80$ and their triangle at most $21$. If the offending occurrence fits in one lap take it whole, $q>t$, to obtain
\[
 E(B')\le E(B)+133-q+\pos{|q-n|-11},\qquad
 B'=\can_{r-1}(v\cdot R).
\]
For $q\le n-11$ the decrease is at least $2q-n-122>1$ since $2t-n\ge123$. For $|q-n|<11$ it exceeds $n-144$, and for $q\ge n+11$ it is at least $n-122$.
If the occurrence wraps, rotate to start there and take just the lap, so $q>t-1$, $R=1$, $B'=\can_{r-1}(v)$. The decrease for $q\le n-11$ is at least $2q-n-61$, for $|q-n|<11$ it exceeds $n-83$, and for $q\ge n+11$ it is at least $n-61$. Each contradicts the choice within one of the infimum. This refines \cite[Lemma~20.13]{III}.

\begin{lemma}[End occurrences, $5.12^+$ and $7.24^+$ \new]\label{lem:end}
A long occurrence in a family word with no long neighbour on one side and measure $\le H-31$ wins unturned. Assume IH~1--12 at rank $r$ and the previous ranks. Suppose $A=XWX^{-1}\in\Can_{r-1}$, $W$ cyclically reduced and $30$-free of rank $r$, and $W^n\ne1$ in $G_r$. Write $\can_{r-1}(A^N)=T\widetilde A^{N-\gamma}S$ for all large $N$ by old IH~13, with $\widetilde A$ conjugate to $A$ in $G_{r-1}$. Every positive power of $\widetilde A$ is $111$-free of rank $r$, and $\can_r(A^N)$ has the same eventual period $\widetilde A$, with possibly changed ends and exponent offset.
\end{lemma}
\idea With one face the kept reading is $<\Lambda+21$, the opposite $>n-20-21-\Lambda$. For propagation put $D=\widetilde A=\rho^k$ with $\rho$ primitive. A current root of length $p$ cannot agree with the $\rho$-line for $p+|\rho|$ letters since $D^n\ne1$ in $G_r$. Consider the cyclic cores of the old canonical forms of $A^{2^j}$ as in ART, Lemma~7.24 and Paper~IV, Lemma~{20.45}. If all are $30$-free, a late core contains $D^3$. The inverse ends cannot both reach a full lap into the periodic block since a rotation of $D$ cannot equal its inverse. A reading of $111p$ letters would have length $<|D|+p$, hence fit in three laps.

Otherwise square the preceding core at the first failure. It contains a tenth, since otherwise stripping inverse ends after the old triangle leaves at most three tenth-free pieces. Thus neither input side swallows the core. The new core lies in two surviving pieces about an old side. Splicing at the middle tenth of its thirtieth power on further squaring gives a repeated block consisting of a core segment and an old side. Arbitrarily long agreement identifies its line with the $D$-line. The lap costs $30,10,30,10$ periods as strict bounds, with at most another $30$ on cutting. Thus even a partial lap costs $<110$ periods. A reading of $111p$ letters contains a rotated lap and exceeds the period sum.

Old IH~12 at the two ends gives $\can_{r-1}(D^N)=E_1M_NE_2$ with old sides and a subword $M_N$ of $D^N$ growing without bound, since each cut takes less than $10|\rho|$ letters. A long reading meeting both sides contains $M_N$. If $|M_N|\ge p+|\rho|$, periodicity contradicts survival as above. Otherwise once $|M_N|\ge2|\rho|$ we have $p>|\rho|$, so the reading costs $<10+2+10=22$ periods. Middle readings cost $<111\le H-52$. Those meeting one end cost $<121\le H-31$ and have no further long neighbour there by the overlap and end costs $<11+10$. Thus the decision fixes the word in its evaluation domain.

Fix one such $X_N=\can_{r-1}(D^N)$ and lengthen a central $D^{10}$ by current IH~11 on $\rho$. The old end triangles identify the result with $D^{N+i}$ in the group for $i$ inserted laps. Reserve a central $D^{10}$ with more than $|\can_r(T)|+10$ copies of $D$ before it and more than $|\can_r(S)|+10$ after it. Multiply by these canonical ends on the left and right. Cancellation costs at most the respective multiplier length and a tenth-free side cannot cross ten more copies. Thus both products preserve the central power. Lengthen it again by IH~11. By the old end congruences and IH~8 the resulting forms are $\can_r(A^M)$ for all sufficiently large $M$, with the same period $D$.

\begin{lemma}[IH 13 \new]\label{lem:ih13}
If $A^n\not\equiv1$ in $G_r$, there exist words $W,Z,\widetilde A$, with $\widetilde A$ conjugate to $A$ in $G_r$, and integers $K,M_0$ such that
\[
                 \can_r(A^M)=W\widetilde A^{M-K}Z\qquad(M\ge M_0).
\]
\end{lemma}
\idea
Apply Lemma~\ref{lem:conjugate} to $A$. In (a), old IH~13 gives the power formula for $B$, and Lemma~\ref{lem:end} carries its period to rank $r$ since the core is $30$-free. In (b), write $Y=V^k$ with $V$ primitive. The old end triangles and old IH~11 give fixed ends around $V^N$ with bound $t+\tau=n-\dd$. For every primitive cyclically reduced $V$ whose tenth occurs in an old canonical word and some positive power of which is conjugate to $A$, survival of $A^n$ gives $V\in\Cycl_{r-1}$ and $V^n\ne1$ in $G_r$. Such a $V$ has a marked shift at higher ranks, and at rank two it has a marked shift or is a letter word. Whenever $LV^NR\in\SCan_{n-\dd,r}$ for every $N\ge N_1$, the fixed-end comparisons give fixed $L_*,Y_*,R_*$ and $N_2\ge\max(N_1,\gamma)$ with $\D(LV^NR)=L_*Y_*^{N-\gamma}R_*$ for $N\ge N_2$, where $Y_*$ is conjugate to $V$ in $G_r$. The offsets are $2m$ for $m$ reserved laps at each end or $28$ for fourteen at each end, including the letter case. For this formula compare \cite[Lemmas~20.39 and~20.40]{III} with Paper~IV, Lemmas~{20.42} and~{20.43}. Proposition~\ref{prop:single} (Paper~IV, Lemma~{4.1}(d)) identifies this output with the canonical form on $\SCan_{n-\dd,r}$. Taking $N=kM-2\tau$ gives the period for $Y^M$. In either case pad a marked tenth of the primitive root of the resulting period before adjoining the fixed conjugating ends for $A$. The two product triangles leave the mark intact, and current IH~11 lengthens it. This gives the asserted formula by IH~8 \cite[Lemmas~20.14 and~20.41]{III}.
The input for the old product comparison satisfies $K<n-(n-\mu_0)-21$, at the floor $228.5<229$. This completes the extension as in \cite[Lemmas~20.1 and~20.2]{III}. The proofs of the conjugate choice and power formula are in Paper~IV, Lemmas~{20.13}, {20.14}, {20.44}, {20.45}, {20.46}, {20.15} and~{20.1}.

\section{Infinitude}\label{sec:limit}
\begin{proof}[Proof of Theorem~\ref{thm:main}]
For $n\ge377$ apply \cite[Theorem~1.1]{III}. Otherwise construct all ranks as above. As in \cite[\S21]{III}, for two words fixed at every rank the surviving ends of their product are nested after the fixed maximal cancellation. Their lengths stabilize. The unchanged-ends clause fixes the output side, so the product stabilizes. Letters are fixed by IH~4. Multiply by one letter at a time and use IH~8 to obtain a stable canonical value of every word.

Let $N_*$ be the normal closure of the rank relators. If some $n$-th power survives modulo $N_*$, take the stable representative $A=XWX^{-1}$ of its base, with $W$ cyclically reduced. Choose $i_0$ above all ranks containing $b^n$ with $|b|\le|W|$. This is possible by finiteness and disjointness. Hence $W$ is $30$-free of every higher rank. Apply IH~13 at $i_0$ and Lemma~\ref{lem:end} successively. The same nonempty period has a tenth power in canonical words at all higher ranks and by nesting at all ranks. The primitive root of that period therefore has its $n$-th power in a relator rank by ART, Lemma~8.5. Conjugacy contradicts survival. Thus $F/N_*=B(m,n)$. Equality modulo $N_*$ already holds at a finite rank, so by IH~8 it is equivalent to equality of stable forms.

The positive binary overlap-free word of \cite{Thue} is cube-free. Its prefixes have all current readings shorter than three periods, hence are fixed at every rank by IH~4 and~6 since $H-52\ge114.5$. Distinct lengths give infinitely many elements. The stabilization and the passage to the limit are given in Paper~IV, Section~{21}.
\end{proof}

\section{Formal verification}
Theorem~\ref{thm:main} is formalized in Lean~4 with Mathlib. The theorem
\begin{center}
\texttt{BurnsideOdd.Odd333.burnside\_infinite\_odd\_333}
\end{center}
states that $B(m,n)$ is infinite under the hypotheses $2\le m$, $n\bmod 2=1$ and $333\le n$.
The formal proof is in the repository
\begin{center}
\url{https://github.com/ai-math-edu-lab/BurnsideOdd}.
\end{center}
  \section*{Acknowledgements}
  This work was carried out with an agentic workflow in which the large language
  models ChatGPT (OpenAI) and Claude (Anthropic) were used as tools for developing
  and checking the arguments and for preparing the Lean formalization. The authors
  are responsible for the content of the paper. The Maidenhead project served as
  the collaboration space for this work. We are grateful to A.~Atkarskaya,
  E.~Rips and K.~Tent, on whose construction this paper is built.

\end{document}